\documentclass{article}
\usepackage{graphicx} 
\usepackage{url}
\usepackage{amsfonts, amsmath}
\usepackage[margin=1in]{geometry}
\usepackage{amsthm}
\usepackage{xcolor}
\usepackage{appendix}
\usepackage{comment}
\usepackage{placeins}
\usepackage{authblk}

\newtheorem{theorem}{Theorem}
\newtheorem{lemma}{Lemma}

\newtheorem{algorithm}{Algorithm}
\newcommand{\mb}[1]{\mathbf{#1}}
\newcommand{\cc}[1]{\mathcal{#1}}

\title{A greedy approach to approximate tensor diagonalization}
\author[1]{Anna Konstorum}
\author[2]{Anna Ma}
\affil[1]{Department of Mathematics, North Carolina State University}
\affil[2]{Department of Mathematics, University of California, Irvine}
\date{}
\usepackage[parfill]{parskip}
\begin{document}

\maketitle

\begin{abstract}

   Approximate orthogonal diagonalization of symmetric tensors arises in signal processing, independent component analysis, and related problems involving higher-order statistics. Unlike real symmetric matrices, general real symmetric tensors need not admit an exact orthogonal diagonalization, so the problem is typically posed as maximizing superdiagonal energy. We study Jacobi-type methods for third-order real symmetric tensors. We first analyze how a Jacobi rotation redistributes tensor entries. For slices outside the selected pair, the transformation has the same form as a matrix Jacobi rotation, while the two selected slices undergo an additional coupled rotation. We use this structure to give a direct proof that off-superdiagonal energy is non-increasing under an optimal Jacobi rotation. We then use the exact solution of the local rotation problem to develop a new pair-selection strategy, gain-greedy, which selects the pair with the largest achievable increase in the objective. We show that every accumulation point of the gain-greedy iteration is Jacobi diagonal, and therefore locally Jacobi diagonal and stationary diagonal. Numerical experiments across a range of perturbation levels show that gain-greedy makes substantially greater progress per iteration; in computation time, Jacobi-G-max is competitive at low noise, while gain-greedy becomes increasingly favorable as the perturbation level increases.

\end{abstract}

\section{Introduction}

Approximate orthogonal diagonalization of symmetric tensors arises in signal processing, independent component analysis, blind source separation, and related problems involving higher-order statistics \cite{comon1994independent,comon1994tensor}. Given a real symmetric tensor, the objective is to identify an orthogonal change of coordinates that concentrates as much of its mass as possible on the superdiagonal. In applications, the resulting transformation can reveal latent components or sources whose higher-order interactions are represented by the tensor \cite{de2001independent}.

Unlike real symmetric matrices, general symmetric tensors need not admit an exact orthogonal diagonalization \cite{comon1994tensor}. Exact diagonalizability is restricted to special classes, including orthogonally decomposable tensors, and the problem must therefore generally be posed as an approximation problem \cite{robeva2016orthogonal}. Approximate orthogonal symmetric tensor diagonalization thus seeks an orthogonal transformation that maximizes superdiagonal energy, or equivalently minimizes the energy contained in the off-superdiagonal entries \cite{li2019approximate}.

Jacobi-type algorithms provide a natural computational framework for this problem. In such methods, the transformation is updated through a sequence of Givens rotations, reducing each step to the optimization of a small subtensor associated with a selected pair of indices. Early work by Comon developed tensor diagonalization in the context of independent component analysis \cite{comon1994independent, comon1994tensor}, and De Lathauwer, De Moor, and Vandewalle derived explicit solutions for the local third-order tensor diagonalization problem \cite{de2001independent}. Subsequent work by Ishteva, Absil, and Van Dooren and by Li, Usevich, and Comon developed gradient-based Jacobi methods and established convergence results for several variants \cite{ishteva2013jacobi, li2018globally, li2019approximate}, while Usevich, Li, and Comon later extended this framework to a broader class of matrix and tensor diagonalization problems over the unitary group \cite{usevich2020approximate}. More recent work has further examined the convergence of approximate orthogonal tensor diagonalization methods \cite{begovic2023convergence}.

Although the optimal rotation can be computed once a pair of indices has been fixed, the choice of that pair remains an important component of the algorithm. Cyclic methods visit pairs in a prescribed order, while gradient-based methods favor pairs associated with a large instantaneous change in the objective \cite{ishteva2013jacobi,li2018globally}. For symmetric third-order tensors, however, the local optimization problem contains enough structure to calculate the exact objective increase attainable by the optimal rotation for each candidate pair \cite{de2001independent}. This raises the possibility of selecting pairs directly according to their achievable gain.

In this work, we analyze how a Jacobi rotation redistributes mass within a third-order real symmetric tensor and use this structure to develop greedy pair-selection strategies. We establish several invariance properties of the tensor update and obtain a direct accounting of the movement of diagonal and off-superdiagonal energy. This analysis provides an alternative proof that the off-superdiagonal energy is monotonically non-increasing under an optimal Jacobi rotation. Finally, we introduce a gain-greedy method that selects the pair producing the largest exact increase in superdiagonal energy, establish stationarity of its accumulation points, and show numerically that its advantage over existing pair-selection strategies becomes more pronounced as the tensor moves farther from the exactly diagonalizable setting.

\section{Problem formulation and preliminaries}

\subsection{Notation}

Scalars, vectors, matrices, and tensors are represented by lower-case letters ($a$), lower-case bold-face letters ($\mb{a}$), uppercase bold-face letters ($\mb{A}$), and calligraphic uppercase letters ($\cc{A}$), respectively.  Column $j$ of a matrix $\mb{A}$ is written compactly as $\mb{a}_j$, and the $(i,j)$ entry of $\*{A}$ is written as $a_{ij}$.  Iteration indices are indicated by parenthesized superscripts, e.g., $\mathcal{A}^{(r)}$ and $\mb{Q}^{(r)}$.  The $k$th frontal slice of a tensor $\cc{A}$ ($\cc{A}_{::k}$) is denoted as $\mb{A}^{[k]}$.  Let $\mathcal{S}_n$ denote the set of real symmetric third-order tensors in $\mathbb{R}^{n\times n\times n}$, and let 
    \[ \cc{S}\cc{O}(n)=\{\mb{Q}\in\mathbb{R}^{n\times n}:\mb{Q}^\top\mb{Q}=\mb{I}, \ \det(\mb{Q})=1\} \]
denote the special orthogonal group.
    
Let $\mathcal{X} \in \mathbb{R}^{I \times J \times K}$, 
   
\begin{itemize} 
    \item The \textbf{mode-$n$ matricization (unfolding)}, denoted $\mathbf{X}_{(n)}$ obtained by flattening $\mathcal{X}$ along mode $n$ has the following dimensions,
            \[
            \mathbf{X}_{(1)} \in \mathbb{R}^{I \times JK}, \quad
            \mathbf{X}_{(2)} \in \mathbb{R}^{J \times IK}, \quad
            \mathbf{X}_{(3)} \in \mathbb{R}^{K \times IJ}.
            \]
    \item The \textbf{$n$-mode product:} (with $n=1$ for demonstration) is defined as
            \[
            \mathcal Y =\mathcal{X} \times_1 \mathbf{U} \in \mathbb{R}^{L \times J \times K}, \text{ with } \mathbf{U} \in \mathbb{R}^{L \times I}, 
            \text{(matricized form: } \mathbf{Y}_{(1)} = \mathbf{U}\mathbf{X}_{(1)}).\]
\end{itemize}

\subsection{Optimization formulation}

Given a real-valued symmetric tensor
$\cc{A} \in \mathbb{R}^{n \times n \times n}$, we seek an orthogonal
transformation $\mb{Q} \in \cc{S}\cc{O}(n)$ such that
\begin{equation}
    \cc{D}
    =
    \cc{A}
    \times_1 \mb{Q}^\top
    \times_2 \mb{Q}^\top
    \times_3 \mb{Q}^\top
    \label{eqn:objective}
\end{equation}
is as close to diagonal as possible. More precisely, we seek to minimize
the off-superdiagonal energy of $\cc{D}$,
\[
    \min_{\mb{Q} \in \cc{S}\cc{O}(n)}
    \left\|
        \operatorname{offdiag}(\cc{D})
    \right\|_F^2,
\]
where $\operatorname{offdiag}(\cc{D})$ denotes the tensor obtained by
setting the superdiagonal entries $\cc{D}_{iii}$ to zero.

Because the transformation in Equation \eqref{eqn:objective} is orthogonal in each mode, the total tensor energy is preserved. In particular, the total energy can be decomposed into its superdiagonal and off-superdiagonal components as
\[
\|\mathcal{A}\|_F^2
=
\sum_{i=1}^n \mathcal{D}_{iii}^2
+
\|\operatorname{offdiag}(\mathcal{D})\|_F^2.
\]
Thus, minimizing the off-superdiagonal energy is equivalent to maximizing the superdiagonal energy,
\[
\max_{\mathbf{Q}\in SO(n)}
\sum_{i=1}^n \mathcal{D}_{iii}^2.
\]

Unlike real-valued symmetric matrices, not every real-valued symmetric
tensor can be diagonalized by an orthogonal transformation
\cite{comon1994tensor,li2019approximate, robeva2016orthogonal}.
The tensors for which such an exact diagonalization is possible are
the \emph{orthogonally decomposable}, or \emph{odeco}, tensors. Following
\cite{robeva2016orthogonal}, a symmetric tensor $\cc{A}$ is odeco if it
can be written as
\[
    \cc{A}
    =
    \sum_{k=1}^{n}
    \lambda_k \,
    \*u_k \otimes \*u_k \otimes \*u_k,
\]
where $\lambda_k \in \mathbb{R}$ and
$\{\*u_1,\ldots,\*u_n\}$ is an orthonormal basis of
$\mathbb{R}^n$.  Equivalently, Li, Usevich, and Comon identify the odeco tensors with the orthogonal orbit of the set of diagonal symmetric tensors \cite{li2019approximate}. Therefore, a symmetric tensor is odeco precisely when it can be transformed to a diagonal tensor by applying the same orthogonal transformation in each mode.

The class of odeco tensors is, however, a proper subset of the class of
real-valued symmetric tensors
\cite{li2019approximate, robeva2016orthogonal}. Thus, for a
general symmetric tensor, exact orthogonal diagonalization cannot be
assumed to exist. The optimization problem above instead seeks the
orthogonal representative of $\cc{A}$ having maximal superdiagonal
mass, or equivalently minimal off-superdiagonal mass.

\section{Background}

\subsection{Symmetric matrix diagonalization using the classical Jacobi method}
\label{sec:symmetric_jacobi_diag}
Consider a real-valued symmetric matrix $\mb{A} \in \mathbb{R}^{n \times n}$ and, for a pair of indices $1 \leq p < q \leq n$, the Givens rotation matrix $\mb{G}(p,q,\theta) \in \mathbb{R}^{n \times n}$, defined as
\begin{equation}
\mb{G}(p,q,\theta)
=
\begin{bmatrix}
1      &        &        &        &        &        & 0 \\
       & \ddots &        &        &        &        &   \\
       &        & \cos\theta &        & -\sin\theta &        &   \\
       &        &        & \ddots &        &        &   \\
       &        & \sin\theta &        & \cos\theta  &        &   \\
       &        &        &        &        & \ddots &   \\
0      &        &        &        &        &        & 1
\end{bmatrix},
\label{eqn:givensrotation}
\end{equation}
where the nontrivial entries occur in rows and columns p and q.

In Jacobi's method, an iterative sequence of matrices $\{\mb{A}^{(r)}\}_{r=1}^{\infty}$ is produced via
\begin{equation}
\label{eqn:jacobi}
\mb{A}^{(r)}
=
{\mb{G}^{(r)}}^\top
\mb{A}^{(r-1)}
\mb{G}^{(r)}, \quad \mb{G}^{(r)}
:=
\mb{G}\bigl(p^{(r)},q^{(r)},\theta^{(r)}\bigr).
\end{equation}

Given $p^{(r)}$ and $q^{(r)}$, one can choose $\theta^{(r)}$ such that the transformation
$\widetilde{\mb{A}} = \mb{G}^\top \mb{A} \mb{G} $ satisfies $\widetilde{a}_{p,q} = \widetilde{a}_{q,p} = 0$.  With this choice of $\theta^{(r)}$ and an appropriate strategy for selecting the index pairs, $\mb{A}^{(r)} \to \mb{D}$ as $r \to \infty$, where $\mb{D}$ is a diagonal matrix whose diagonal entries are the eigenvalues of $\mb{A}$, up to ordering. The convergence behavior is partly dependent on the choice of $(p,q)$ indices for each $\mb{G}^{(r)}$ \cite{DemmelNLA1997}.

\emph{Choosing $\theta$.}
We fix $r$ and suppress the iteration index in this section for simplicity of presentation. Once $p$ and $q$ are chosen, we choose the rotation angle so that $ \widetilde{a}_{p,q} = \widetilde{a}_{q,p} = 0$, where $\widetilde{\mb{A}} = \mb{G}^\top \mb{A} \mb{G}$.  We follow the presentation in \cite{DemmelNLA1997}.

Note that the determination of the Jacobi rotation angle depends only on the $p,q$ rows and columns of $\mb{A}$, and in particular on the $(p,p)$, $(q,q)$, $(p,q)$, and $(q,p)$ entries. Therefore, we need only consider the $2 \times 2$ principal submatrix
\[
\mb{C}
=
\mb{A}_{\{p,q\},\{p,q\}}
=
\begin{bmatrix}
c_{11} & c_{12} \\
c_{21} & c_{22}
\end{bmatrix},
\]
together with the corresponding $2 \times 2$ submatrix of the Givens rotation,
\[
\mb{J}
=
\mb{G}_{\{p,q\},\{p,q\}}
=
\begin{bmatrix}
\cos\theta & -\sin\theta \\
\sin\theta & \cos\theta
\end{bmatrix}.
\]
Since $\mb{A}$ is symmetric, $\mb{C}$ is also symmetric, so that $c_{12}=c_{21}$. The action of the Jacobi rotation on this submatrix is
\begin{equation}
\begin{bmatrix}
\lambda_1 & 0 \\
0 & \lambda_2
\end{bmatrix}
=
\begin{bmatrix}
\widetilde{c}_{11} & \widetilde{c}_{12} \\
\widetilde{c}_{21} & \widetilde{c}_{22}
\end{bmatrix}
=
\begin{bmatrix}
\cos\theta & -\sin\theta \\
\sin\theta & \cos\theta
\end{bmatrix}^{T}
\begin{bmatrix}
c_{11} & c_{12} \\
c_{21} & c_{22}
\end{bmatrix}
\begin{bmatrix}
\cos\theta & -\sin\theta \\
\sin\theta & \cos\theta
\end{bmatrix}
=
\mb{J}^\top\mb{C}\mb{J}.
\label{eqn:matdiag}
\end{equation}
Here, $\lambda_1$ and $\lambda_2$ are the eigenvalues of $\mb{C}$. One can multiply out the right-hand side of Equation~\ref{eqn:matdiag} and set the off-diagonal elements to zero to determine $\cos\theta$ and $\sin\theta$, or equivalently compute the eigendecomposition of the symmetric $2 \times 2$ submatrix $\mb{C}$.

\subsection{Approaches for approximate orthogonal symmetric tensor diagonalization}
\label{sec:approaches}

We can write the objective function for diagonalizing a symmetric tensor
$\cc{A} \in \mathbb{R}^{n \times n \times n}$ as
\begin{equation}
f(\mb{Q})
=
\left\|
\operatorname{diag}
\left(
\cc{A}
\times_1 \mb{Q}^\top
\times_2 \mb{Q}^\top
\times_3 \mb{Q}^\top
\right)
\right\|_F^2,
\label{eqn:obj_sym}
\end{equation}
where $\mb{Q} \in \cc{S}\cc{O}(n)$. As discussed in Section~2.2,
our goal is to maximize $f(\mb{Q})$.

The tensor Jacobi iterative method produces a sequence
$\{\cc{A}^{(r)}\}_{r=0}^{\infty}$ such that
\begin{equation}
\cc{A}^{(r)}
=
\cc{A}^{(r-1)}
\times_1 {\mb{G}^{(r)}}^\top
\times_2 {\mb{G}^{(r)}}^\top
\times_3 {\mb{G}^{(r)}}^\top,
\label{eq:jacobi-tensor}
\end{equation}
where $\mb{G}^{(r)}$ is a Givens rotation of the form defined
by Equation \eqref{eqn:givensrotation}.

A general Jacobi framework for symmetric orthogonal tensor
diagonalization is given in \cite{li2019approximate}.

\begin{algorithm}
\label{alg:jacobi}
Input: $\cc{A} \in S_n$, $\mb{Q}^{(0)}=\mb{I}$,
$\cc{A}^{(0)}=\cc{A}$.\\
Output: Sequences $\{\mb{Q}^{(r)}\}$ and $\{\cc{A}^{(r)}\}$,
$r \in \mathbb{N}$.\\
For $r=1,2,\ldots$ until a stopping criterion is satisfied:
\begin{enumerate}
    \item Choose a pair $(p_r,q_r)$ according to a pair-selection rule.

    \item Compute the smallest magnitude angle $\theta_r^* \in [{-\pi/4},{\pi/4}]$ that maximizes
    \[
    h^{(r)}(\theta)
    =
    f\!\left(
    \mb{Q}^{(r-1)}
    \mb{G}(p_r,q_r,\theta)
    \right).
    \]

    \item Update
    \[
    \mb{Q}^{(r)}
    =
    \mb{Q}^{(r-1)}
    \mb{G}(p_r,q_r,\theta_r^*).
    \]

    \item Update
    \[
    \cc{A}^{(r)}
    =
    \cc{A}^{(r-1)}
    \times_1 \mb{G}(p_r,q_r,\theta_r^*)^\top
    \times_2 \mb{G}(p_r,q_r,\theta_r^*)^\top
    \times_3 \mb{G}(p_r,q_r,\theta_r^*)^\top,
    \]
    equivalently,
    \[
    \cc{A}^{(r)}
    =
    \cc{A}^{(0)}
    \times_1 {\mb{Q}^{(r)}}^\top
    \times_2 {\mb{Q}^{(r)}}^\top
    \times_3 {\mb{Q}^{(r)}}^\top.
    \]
\end{enumerate}
\end{algorithm}

To describe the gradient-based pair-selection rules below, we first
introduce some notation following
\cite{ishteva2013jacobi,li2018globally}. For a pair $i<j$, let
\[
\mb{\delta}_{i,j}
=
\left.
\frac{d}{d\theta}
\mb{G}(i,j,\theta)
\right|_{\theta=0},
\qquad
\mb{d}_{i,j}(\mb{Q})
=
\mb{Q}\mb{\delta}_{i,j}.
\]
For a differentiable objective function
$f:\cc{S}\cc{O}(n)\rightarrow\mathbb{R}$, the projected gradient can
be written as
\[
\operatorname{Proj}\nabla f(\mb{Q})
=
\mb{Q}\mb{\Lambda}(\mb{Q}),
\]
where
\begin{equation}
\mb{\Lambda}(\mb{Q})
=
\frac{
\mb{Q}^{\top}\nabla f(\mb{Q})
-
\nabla f(\mb{Q})^{\top}\mb{Q}
}{2}.
\label{eqn:lambda}
\end{equation}
The matrix $\mb{\Lambda}(\mb{Q})$ is skew-symmetric.

For the third-order symmetric tensor diagonalization objective
in~\eqref{eqn:obj_sym}, define the current transformed tensor
\[
\cc{W}
=
\cc{A}
\times_1 \mb{Q}^{\top}
\times_2 \mb{Q}^{\top}
\times_3 \mb{Q}^{\top},
\]
with entries $w_{ijk}$. Then, for $i<j$ \cite{li2019approximate},
\begin{equation}
\Lambda_{ij}(\mb{Q}) = 3\left(w_{ijj}w_{jjj} - w_{iii}w_{iij} \right),
\label{eqn:lambda_tensor}
\end{equation}

\subsubsection{Jacobi-G}

A gradient-based strategy for selecting the rotation pair was proposed by Ishteva, Absil, and Van Dooren \cite{ishteva2013jacobi} in the context of symmetric low multilinear rank approximation and was subsequently termed the Jacobi-G algorithm by Li, Usevich, and Comon \cite{li2018globally}.  Given a parameter \[ 0 < \epsilon \leq \frac{2}{n}, \] Jacobi-G selects a pair $(i,j)$ satisfying
\begin{equation}
\left| \left\langle \operatorname{Proj}\nabla f(\mb{Q}), \mb{d}_{i,j}(\mb{Q}) \right\rangle \right| \geq \epsilon \left\| \operatorname{Proj}\nabla f(\mb{Q}) \right\|_F.
\label{eq:jacobig_gradient}
\end{equation}
Li et al.\ show that this condition is equivalently written as
\begin{equation}
2\left|\Lambda_{i,j}(\mb{Q})\right| \geq \epsilon\|\mb{\Lambda}(\mb{Q})\|_F.
\label{eq:jacobig}
\end{equation}
For $0<\epsilon\leq 2/n$, at least one pair satisfying \eqref{eq:jacobig} always exists \cite{li2018globally}.  Once a qualifying pair $(p_r,q_r)$ is selected, the rotation angle $\theta_r^*$ is chosen, as in Algorithm~1, to maximize the corresponding local objective $h^{(r)}(\theta)$.

The pair satisfying \eqref{eq:jacobig} is not necessarily unique.  For example, the pairs may be examined in a cyclic order, and the first pair satisfying the gradient criterion may be selected.  For the simultaneous orthogonal diagonalization problem, Li et al.\ establish global convergence of Jacobi-G to a stationary point for symmetric tensors of order two and three \cite{li2018globally}.

\subsubsection{Jacobi-G-max}

Jacobi-G-max is a greedy variant of Jacobi-G introduced by Li, Usevich, and Comon \cite{li2018globally}. Rather than selecting any pair that satisfies
the threshold condition \eqref{eq:jacobig}, Jacobi-G-max selects the pair corresponding to the largest-magnitude entry of $\mb{\Lambda}(\mb{Q})$,
\begin{equation}
(p_r,q_r) = \arg\max_{i<j} \left| \Lambda_{ij}(\mb{Q}^{(r-1)}) \right|.
\label{eq:jacobigmax}
\end{equation}

This choice satisfies the Jacobi-G condition with $\epsilon=2/n$ \cite{li2018globally}. As in Jacobi-G, once the maximizing
pair $(p_r,q_r)$ is selected, the rotation angle $\theta_r^*$ is chosen, as in Algorithm~1, to maximize the corresponding local objective $h^{(r)}(\theta)$.

For the third-order symmetric tensor diagonalization objective considered here, the entries $\Lambda_{ij}(\mb{Q})$ are given explicitly by Equation \eqref{eqn:lambda_tensor}. Thus, Jacobi-G-max greedily selects the pair associated with the largest-magnitude component of
$\mb{\Lambda}(\mb{Q})$. Identifying this pair requires examining all
candidate pairs, in contrast to a threshold-based implementation of
Jacobi-G, which may select any pair satisfying \eqref{eq:jacobig}.

\section{Results}
\subsection{Structural properties of tensor Jacobi rotations}

\subsubsection{Movement of mass during tensor diagonalization}
Here, we evaluate the movement of mass for one iteration in Algorithm \ref{alg:jacobi} with objective function Equation \eqref{eqn:obj_sym}. For $\cc{A} \in \mathcal{S}_n$,
\begin{equation}
\cc{A}^{*} = \cc{A} \times_1 \mb{G}^\top \times_2 \mb{G}^\top \times_3 \mb{G}^\top,
\label{eqn:givens}
\end{equation}

where $\mb{G} = \mb{G}_{p,q,\theta}$ is the Givens rotation matrix (Equation \eqref{eqn:givensrotation}).

\begin{lemma} 
Let $\mb{G} = \mb{G}_{p,q,\theta} \in \mathbb{R}^{n \times n}$ be a Givens rotation matrix for fixed $p,q \in \{1,\ldots,n\}$ and $\theta \in \mathbb{R}$. Then for $$\mathcal{A}^* := \mathcal{A} \times_1 \mb{G}^\top \times_2 \mb{G}^\top \times_3 \mb{G}^\top$$
    \begin{enumerate}
        \item For $k \neq p,q$, $\| \mb{A^*}^{[k]}\|_F = \| \mb{A}^{[k]}\|_F $
                \item $\| \mb{A^*}^{[p]} \|^2_F + \|\mb{A^*}^{[q]}\|^2_F = \| \mb{A}^{[p]} \|^2_F + \|\mb{A}^{[q]}\|^2_F$,
    \end{enumerate}
    where $\mb{A^*}^{[k]}$ and $\mb{A}^{[k]}$ are the $k^{th}$ frontal slices of $\mb{A}^*$ and $\mb{A}$ respectively.
    \label{lem:lem1}
\end{lemma}
\begin{proof}
    We prove statement 1 by showing that the rotation $\mb{G}^\top$ applied to each mode unfolding has no impact on the norm of the frontal slices where $k\neq p,q$. To that end, note that 
    \begin{align*}
        \mathcal{A} \times_1 \mb{G}^\top &= \mb{G}^\top \mb{A}_{(1)}  \\
        & = \mb{G}^\top [\mb{A}^{[1]} | \mb{A}^{[2]} | \dots | \mb{A}^{[n]}] \\
        &= [ \mb{G}^\top\mb{A}^{[1]} | G^\top \mb{A}^{[2]} | \dots |  \mb{G}^\top\mb{A}^{[n]}],
    \end{align*}
    where $\mb{A}_{(1)}$ represents the mode-1 unfolding of $\mathcal{A}$. Next, applying $\cdot\times_2~\mb{G}^\top$, we have 
    \begin{align*}
        \mathcal{A} \times_1 \mb{G}^\top \times_2 \mb{G}^\top &= \mb{G}^\top (\mathcal{A} \times_1 \mb{G}^\top)_{(2)}  \\
        & = \mb{G}^\top [ {\mb{A}^{[1]}}^\top \mb{G} |  {\mb{A}^{[2]}}^\top \mb{G} | \dots |  {\mb{A}^{[n]}}^\top \mb{G}] \\ 
        &= [  \mb{G}^\top{\mb{A}^{[1]}}^\top \mb{G} | \mb{G}^\top {\mb{A}^{[2]}}^\top \mb{G} | \dots |  \mb{G}^\top {\mb{A}^{[n]}}^\top \mb{G}].
    \end{align*}
    From this computation, we observe that the first two mode-wise product applications of $\mb{G}^\top$ correspond to applying the Givens rotation to each frontal slice. 
    Then, the application of $\mb{G}^\top$ via a mode-3 product only impacts frontal slices $p$ and $q$, and the remaining frontal slices are unchanged. Since $\mb{G}$ is a rotation matrix, we have for all $k \neq p,q$: 
    $$ \| \mb{A^*}^{[k]}\|_F^2 = \| \mb{G}^\top{\mb{A}^{[k]}}^\top \mb{G} \|^2_F = \|  \mb{A}^{[k]}\|^2_F.$$ 
    This completes the proof of the first statement. 
    
    For the second statement, let $\text{vec}:\mathbb{R}^{n \times n} \rightarrow \mathbb{R}^{1 \times n^2}$ denote the column-wise vectorization (i.e., stacking of columns) of the input frontal slice $\mb{A}^{[k]}$ then the $p$th and $q$th frontal slices of $\mathcal{A} \times_1 \mb{G}^\top \times_2 \mb{G}^\top \times_3 \mb{G}^\top$ can be computed by taking the rows of: 
    \begin{equation}
    \begin{bmatrix}
\text{vec}(\mb{A^*}^{[p]})  \\
\text{vec}(\mb{A^*}^{[q]}) \\
\end{bmatrix}= 
        \begin{bmatrix}
\cos\theta & \sin\theta  \\
 -\sin\theta & \cos\theta \\
\end{bmatrix}
\begin{bmatrix}
\text{vec}(\mb{G}^\top{\mb{A}^{[p]}}^\top \mb{G})  \\
\text{vec}(\mb{G}^\top{\mb{A}^{[q]}}^\top \mb{G}) \\
\end{bmatrix},
\label{eq:ApAq}
    \end{equation}
    and applying the ``inverse" of the \text{vec} operator, where $\text{vec:}~\mathbb{R}^{n \times n} \rightarrow \mathbb{R}^{1 \times n^2}$ vectorizes a matrix by column wise stacking then transposing. For notational simplicity, let $p_v =\text{vec}(\mb{G}^\top{\mb{A}^{[p]}}^\top \mb{G}) $, $q_v = \text{vec}(\mb{G}^\top{\mb{A}^{[q]}}^\top \mb{G})$, and $\mb{G}_2^\top = \begin{bmatrix}
\cos\theta & \sin\theta  \\
 -\sin\theta & \cos\theta \\
\end{bmatrix}.$ Then we have the following: 
\begin{align*}
\| \mb{A^*}^{[p]} \|^2_F + \|\mb{A^*}^{[q]}\|^2_F &= \left\| \mb{G}_2^\top
\begin{bmatrix}
p_v  \\
q_v \\
\end{bmatrix} \right\|^2_F \\
&=   \left\| \begin{bmatrix}
p_v  \\
q_v \\
\end{bmatrix} \right\|^2_F = \| p_v \|^2_F + \| q_v \|^2_F \\
&=  \| \mb{G}^\top{\mb{A}^{[p]}}^\top \mb{G} \|^2_F + \|\mb{G}^\top{\mb{A}^{[q]}}^\top \mb{G} \|^2_F \\
&= \|\mb{A}^{[p]} \|^2_F + \|\mb{A}^{[q]}  \|^2_F,
\end{align*}
where the first equality follows from \eqref{eq:ApAq}, the next equality follows from the fact that $\mb{G}_2$ is an orthogonal matrix, and the remaining equalities follow by definition of the Frobenius norm. Note that this argument only holds with equality when the norm is squared, due to the third equality.
\end{proof}

Next, we articulate the exact movement of mass during the transform.

\begin{lemma}
\label{lem:move_mass}
Let $\mb{G} = \mb{G}_{p,q,\theta} \in \mathbb{R}^{n \times n}$ be a Givens rotation matrix for fixed $p,q \in \{1,\ldots,n\}$ and $\theta \in \mathbb{R}$. Define $c = \cos{\theta}$ and $s = \sin{\theta}$. Then for 
$$\mathcal{A}' := \mathcal{A} \times_1 \mb{G}^\top \times_2 \mb{G}^\top$$ and
$$\mathcal{A}^* := \mathcal{A} \times_1 \mb{G}^\top \times_2 \mb{G}^\top \times_3 \mb{G}^\top = \mathcal{A}' \times_3 \mb{G}^\top$$

\begin{enumerate}
    \item For $k = 1,2,...n$,
    \begin{enumerate}
        \item $a_{ij}^{\prime[k]} = {a_{ij}}^{[k]}$ $(i,j \ne p,q)$.
        \item $a_{ip}^{\prime[k]} = ca_{ip}^{[k]} + s a_{iq}^{[k]} = a_{pi}^{\prime[k]}$ $(i \ne p,q)$ 
        \item $a_{iq}^{\prime[k]} = -s a_{ip}^{[k]} + c a_{iq}^{[k]} = a_{qi}^{\prime[k]}$ $(i \ne p,q)$
        \item $a_{pq}^{\prime[k]} = cs(a_{qq}^{[k]}-a_{pp}^{[k]}) + (c^2-s^2)a_{pq}^{[k]} = a_{qp}^{\prime[k]}$
        \item $a_{pp}^{\prime[k]} = c^2a_{pp}^{[k]} + 2cs a_{pq}^{[k]} + s^2a_{qq}^{[k]}$ 
        \item $a_{qq}^{\prime[k]} = s^2a_{pp}^{[k]} - 2cs a_{pq}^{[k]} + c^2a_{qq}^{[k]}$
    \end{enumerate}
    \item For $k \ne p,q$, $a_{ij}^{*[k]} = a_{ij}^{\prime[k]}$ for all $i,j \in \{1,\ldots,n\}$.
    \item For $k=p$ or $q$,
    \begin{enumerate}
        \item $a_{ij}^{*[p]} = c a_{ij}^{[p]} + s a_{ij}^{[q]}$ $(i,j \ne p,q)$
        \item $a_{ij}^{*[q]} = -s a_{ij}^{[p]} + c a_{ij}^{[q]}$ $(i,j \ne p,q)$
        \item $a_{ip}^{*[p]} = c^2 a_{ip}^{[p]} + 2cs(a_{iq}^{[p]}) + s^2 a_{iq}^{[q]} = a_{pi}^{*[p]}$ $(i \ne p,q)$
        \item $a_{iq}^{*[q]} = c^2 a_{iq}^{[q]} - 2cs(a_{iq}^{[p]}) + s^2 a_{ip}^{[p]} = a_{qi}^{*[q]}$ $(i \ne p,q)$
        \item $a_{ip}^{*[q]} = (c^2-s^2)a_{ip}^{[q]} + cs(a_{iq}^{[q]} - a_{ip}^{[p]}) = a_{pi}^{*[q]} = a_{iq}^{*[p]} = a_{qi}^{*[p]}$ $(i \ne p,q)$
        \item $a_{pq}^{*[p]} = cs^2a_{qq}^{[q]} + (2c^2s-s^3)a_{qq}^{[p]} + (c^3-2cs^2)a_{pp}^{[q]} - c^2sa_{pp}^{[p]} = a_{pp}^{*[q]} = a_{qp}^{*[p]}$
        \item $a_{pq}^{*[q]} = c^2sa_{qq}^{[q]} + (c^3-2cs^2)a_{qq}^{[p]} + (s^3-2c^2s)a_{pp}^{[q]} + cs^2a_{pp}^{[p]} = a_{qq}^{*[p]} = a_{qp}^{*[q]}$
        \item $a_{pp}^{*[p]} = c^3 a_{pp}^{[p]} + 3c^2sa_{pp}^{[q]} + 3cs^2a_{qq}^{[p]} + s^3a_{qq}^{[q]}$
        \item $a_{qq}^{*[q]} = -s^3 a_{pp}^{[p]} + 3cs^2a_{pp}^{[q]} - 3c^2sa_{qq}^{[p]} + c^3a_{qq}^{[q]}$   
    \end{enumerate}
\end{enumerate}
    
\end{lemma}

\begin{figure}[h]
    \centering
    \includegraphics[width=0.7\textwidth]{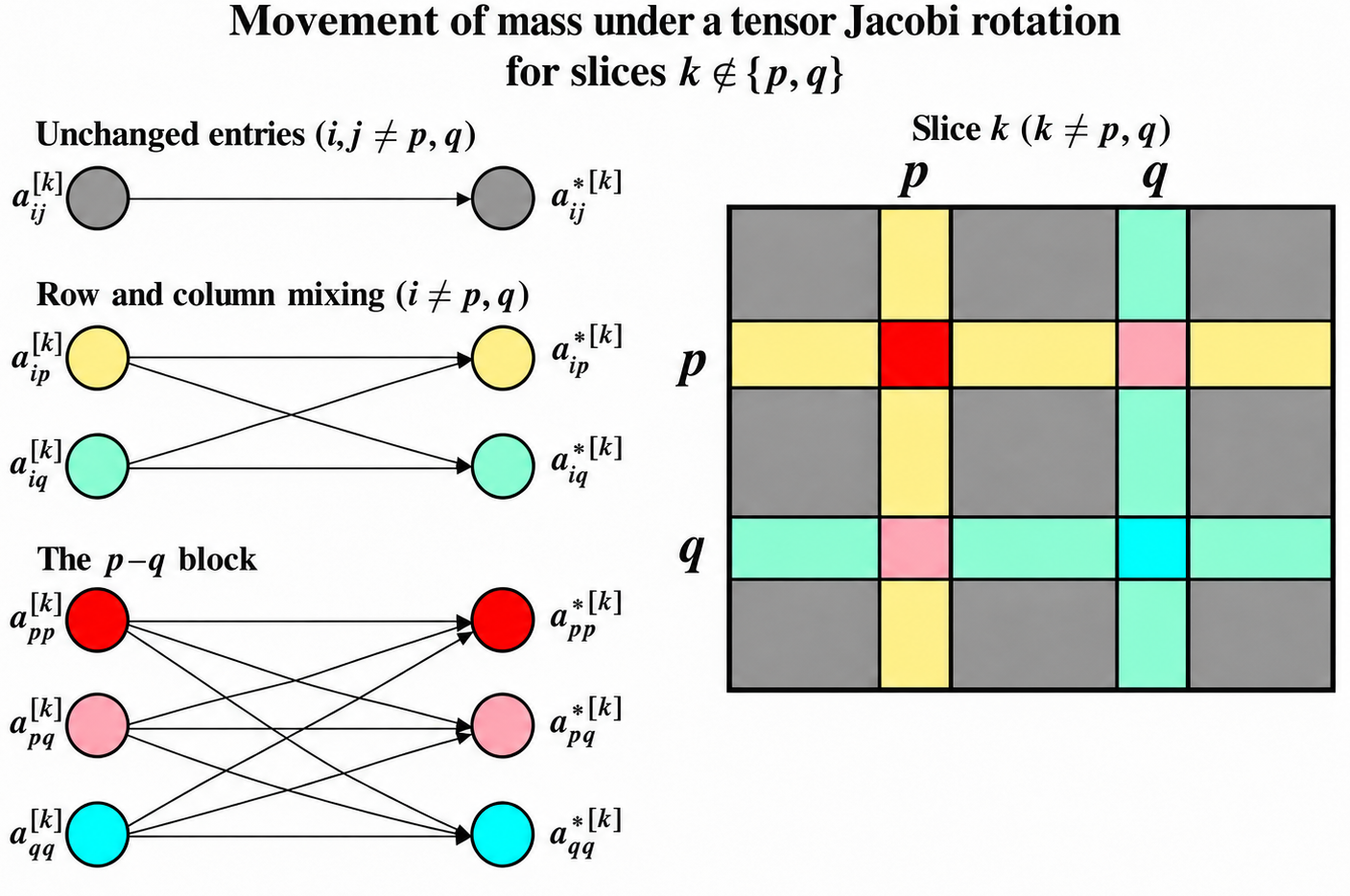}
    \caption{Movement of mass for a frontal slice $k\notin{p,q}$ under a tensor Jacobi rotation. The slice undergoes the same entry-wise mixing as a symmetric matrix under a Givens rotation, although the rotation angle is chosen to optimize the tensor objective. Nodes on the left represent entries before the rotation, nodes on the right represent entries after the rotation, and edges indicate which pre-rotation entries contribute to each post-rotation entry. Shared colors indicate equal entries due to tensor symmetry.}
    \label{fig:graphic-k}
\end{figure}

\begin{figure}[h]
    \centering
     \includegraphics[width=0.8\textwidth]{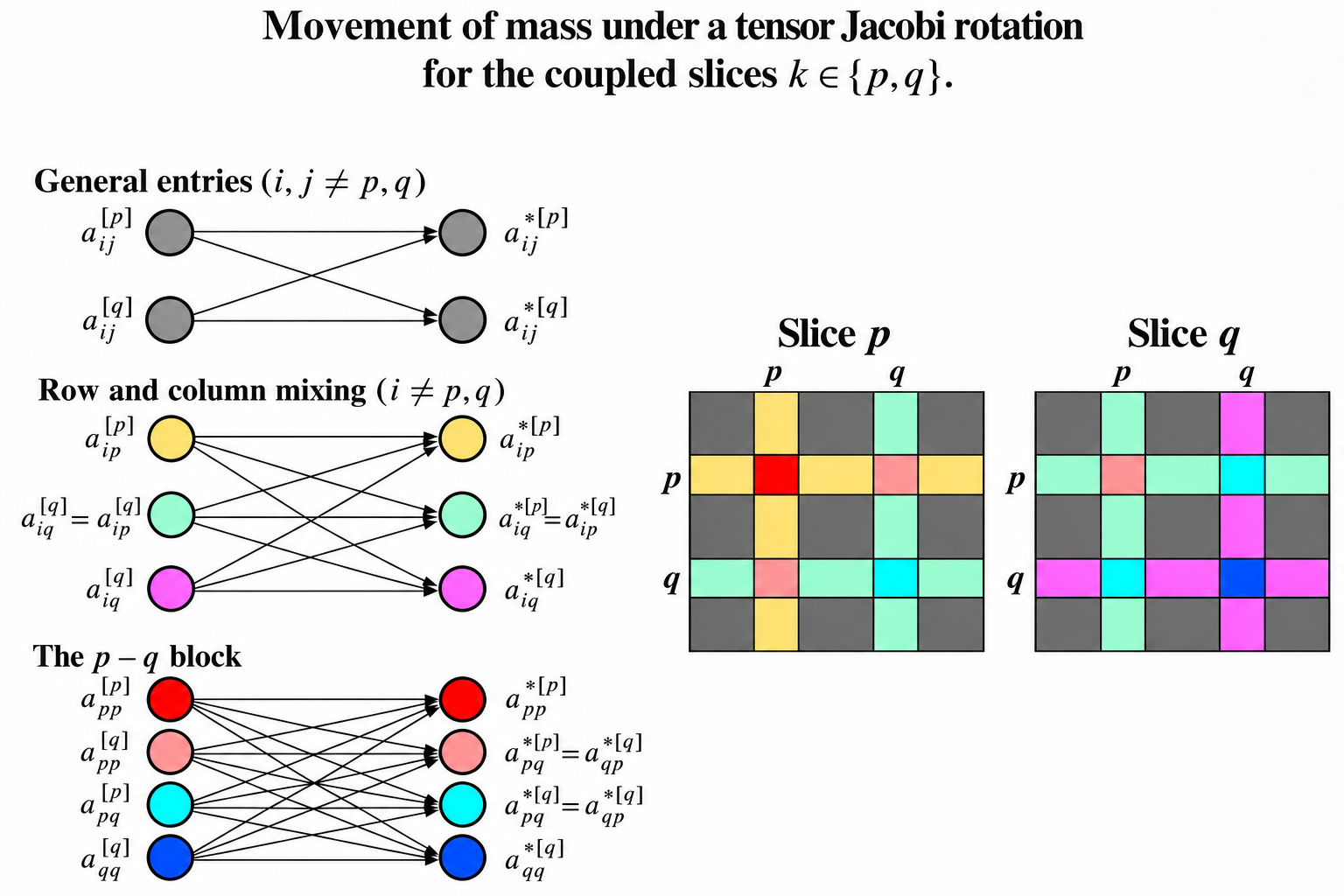}
    \caption{Movement of mass for the coupled frontal slices $p$ and $q$ under a tensor Jacobi rotation. In addition to the within-slice row and column mixing, the third-mode product mixes the $p$th and $q$th slices. Nodes on the left represent entries before the rotation, nodes on the right represent entries after the rotation, and edges indicate which pre-rotation entries contribute to each post-rotation entry. Shared colors indicate equal entries due to tensor symmetry.}
      \label{fig:graphic-pq}
\end{figure}

\begin{proof}
    The first statement follows from the observation in the proof of Lemma~\ref{lem:lem1} that 
    \begin{equation*}
       \mathcal{A}' = \mathcal{A} \times_1 \mb{G}^\top \times_2 \mb{G}^\top = [  \mb{G}^\top{\mb{A}^{[1]}}^\top \mb{G} | \mb{G}^\top {\mb{A}^{[2]}}^\top \mb{G} | \dots |  \mb{G}^\top {\mb{A}^{[n]}}^\top \mb{G}].
    \end{equation*}

The second statement follows from the observation in Lemma~\ref{lem:lem1} that for $k \ne p,q$, $\mb{A}^{*[k]}=\mb{A}^{\prime[k]}$.

    The third statement follows from Equation \ref{eq:ApAq}, where we observe that 
    \begin{align}
        a_{ij}^{*[p]} &= c a_{ij}^{\prime[p]} + s a_{ij}^{\prime[q]} \label{eqn:astarp}\\
        a_{ij}^{*[q]} &= -s a_{ij}^{\prime[p]} + c a_{ij}^{\prime[q]}. \label{eqn:astarq}
    \end{align}
We use Equations \ref{eqn:astarp} and \ref{eqn:astarq} and the identities in statement 1 to obtain the identities in statement 3.         
\end{proof}
Figures~\ref{fig:graphic-k} and~\ref{fig:graphic-pq} illustrate the movement of mass described in Lemma~\ref{lem:move_mass} for $k\notin\{p,q\}$ and $k\in\{p,q\}$, respectively.

\FloatBarrier
\subsubsection{Monotonicity of off-superdiagonal energy}
We examine how the off-superdiagonal energy changes under each Jacobi step. Using the movement-of-mass results from the previous subsection, we obtain a direct proof of the known monotonic non-increase of the off-superdiagonal energy under an optimal Jacobi rotation.

We decompose \(\mathcal{A}^{(r)}\) into its superdiagonal and off-superdiagonal components. Let \(\mathcal{E}^{(r)}\) denote the tensor of off-superdiagonal elements at iteration \(r\). Then
\[
\mathcal{A}^{(r)}=\mathcal{D}^{(r)}+\mathcal{E}^{(r)},
\]
where $\mathcal{D}^{(r)}$ contains only the superdiagonal entries $a_{iii}^{(r)}$.

\begin{lemma}[Monotonic non-increase of off-superdiagonal energy]
\label{lemma:energydec}
Let $\mathcal{A}^{(r)} = \mathcal{A}^{(r-1)} \times_1 {\mb{G}^{(r)}}^\top \times_2 {\mb{G}^{(r)}}^\top \times_3 {\mb{G}^{(r)}}^\top$, where $\mb{G}^{(r)} = \mb{G}(p,q,\theta_r)$ is a Givens rotation and $\theta_r$ is such that 
\begin{equation*}
    \theta_r \in \arg\max_\theta \left[(a_{ppp}(\theta))^2 + (a_{qqq}(\theta))^2\right].
\end{equation*}
Decompose
\[
\mathcal{A}^{(r)} = \mathcal{D}^{(r)} + \mathcal{E}^{(r)},
\]
where $\mathcal{D}^{(r)}$ contains the superdiagonal entries and $\mathcal{E}^{(r)}$ contains all off-superdiagonal entries. Let $\mb{E}^{(r)[k]}$ denote the $k$th frontal slice of $\mathcal{E}^{(r)}$.

Then:
\begin{enumerate}
    \item For $k \ne p,q$,
    \[
    \|\mb{E}^{(r)[k]}\|_F = \|\mb{E}^{(r-1)[k]}\|_F.
    \]
    \item The total off-superdiagonal energy is non-increasing:
    \[
    \|\mathcal{E}^{(r)}\|_F^2 \le \|\mathcal{E}^{(r-1)}\|_F^2.
    \]
\end{enumerate}
\end{lemma}

\begin{proof}
For $k \ne p,q$, Lemma~\ref{lem:move_mass}.1 (a)implies that all entries $a_{ijk}$ with $i,j,k \ne p,q$ remain unchanged, and in particular
\[
a_{kkk}^{(r)} = a_{kkk}^{(r-1)}.
\]
Thus $\mb{D}^{(r)[k]} = \mb{D}^{(r-1)[k]}$, and
\[
\|\mb{E}^{(r)[k]}\|_F^2
= \|\mb{A}^{(r)[k]}\|_F^2 - (a_{kkk}^{(r)})^2.
\]
By Lemma 1.1, $\|\mb{A}^{(r)[k]}\|_F = \|\mb{A}^{(r-1)[k]}\|_F$, and therefore
\[ \|\mb{E}^{(r)[k]}\|_F = \|\mb{E}^{(r-1)[k]}\|_F. \]

Now consider the slices corresponding to $p$ and $q$. From Lemma 1.1,
\[
\|\mb{A}^{(r)[p]}\|_F^2 + \|\mb{A}^{(r)[q]}\|_F^2
=
\|\mb{A}^{(r-1)[p]}\|_F^2 + \|\mb{A}^{(r-1)[q]}\|_F^2.
\]
Using
\[
\|\mb{E}^{(r)[k]}\|_F^2 = \|\mb{A}^{(r)[k]}\|_F^2 - (a_{kkk}^{(r)})^2,
\]
we obtain
\begin{align*}
\|\mb{E}^{(r)[p]}\|_F^2 + \|\mb{E}^{(r)[q]}\|_F^2
&=
\|\mb{A}^{(r)[p]}\|_F^2 + \|\mb{A}^{(r)[q]}\|_F^2
- \left( (a_{ppp}^{(r)})^2 + (a_{qqq}^{(r)})^2 \right) \\
&=
\|\mb{A}^{(r-1)[p]}\|_F^2 + \|\mb{A}^{(r-1)[q]}\|_F^2
- \left( (a_{ppp}^{(r)})^2 + (a_{qqq}^{(r)})^2 \right).
\end{align*}

Since $\theta_r$ is chosen to be a maximizer of $(a_{ppp}(\theta))^2 + (a_{qqq}(\theta))^2$, we have
\[
(a_{ppp}^{(r)})^2 + (a_{qqq}^{(r)})^2
\ge
(a_{ppp}^{(r-1)})^2 + (a_{qqq}^{(r-1)})^2.
\]

Thus
\[
\|\mb{E}^{(r)[p]}\|_F^2 + \|\mb{E}^{(r)[q]}\|_F^2
\le
\|\mb{E}^{(r-1)[p]}\|_F^2 + \|\mb{E}^{(r-1)[q]}\|_F^2.
\]

Combining this with the invariance for $k \ne p,q$ yields
\[
\|\mathcal{E}^{(r)}\|_F^2 \le \|\mathcal{E}^{(r-1)}\|_F^2.
\]
\end{proof}

\subsection{Local pair optimization and gain-greedy selection}
\label{sec:Bmatrix}

The classical matrix Jacobi method and its tensor analogue share a useful local structure. In the matrix case, once a pair $(p,q)$ has been fixed, the rotation angle is determined entirely by the corresponding $2\times2$ principal submatrix. As reviewed in Section~\ref{sec:symmetric_jacobi_diag}, the Jacobi rotation diagonalizes this local symmetric matrix, which can be accomplished via an eigendecomposition.

A similar reduction occurs for the third-order symmetric tensor problem. In particular, by Lemma~\ref{lem:move_mass}, the superdiagonal entries with indices outside $\{p,q\}$ remain unchanged. Thus, for a fixed pair $(p,q)$, we need only consider the $2\times2\times2$ subtensor of $\cc{A}$ indexed by combinations of $p$ and $q$. To that end, let $\cc{C}=\cc{A}_{\{p,q\},\{p,q\},\{p,q\}}\in\mathbb{R}^{2\times2\times2}$. Let
\[
\mb{J}(\theta)=
\begin{bmatrix}
\cos\theta & -\sin\theta\\
\sin\theta & \cos\theta
\end{bmatrix}
\]
denote the nontrivial $2\times2$ block of the Givens rotation, and define $\widetilde{\cc{C}}(\theta)=\cc{C}\times_1\mb{J}(\theta)^\top\times_2\mb{J}(\theta)^\top\times_3\mb{J}(\theta)^\top$. With a slight abuse of notation, we use $h_{pq}(\theta)$ to denote the $\theta$-dependent part of the objective in Algorithm~1. Since the only superdiagonal entries affected by the rotation are those corresponding to $p$ and $q$, we write
\[
h_{pq}(\theta)=\widetilde c_{111}^{\,2}+\widetilde c_{222}^{\,2},
\]
where $\widetilde c_{111}=\widetilde a_{ppp}$ and $\widetilde c_{222}=\widetilde a_{qqq}$. The omitted superdiagonal terms are independent of $\theta$ and therefore do not affect the maximizing angle, derivatives with respect to $\theta$, or the objective gain produced by the rotation.

The optimal rotation angle $\theta$ then satisfies a small eigenvalue problem. In particular, following De Lathauwer, De Moor, and Vandewalle~\cite{de2001independent}, the local objective can be expressed as the Rayleigh quotient
\begin{equation}
h_{pq}(\theta)
=
\mb{q}(\theta)^\top\mb{B}_{pq}\mb{q}(\theta),
\qquad
\mb{q}(\theta)=
\begin{bmatrix}
\cos(2\theta)\\
-\sin(2\theta)
\end{bmatrix},
\label{eq:local_rayleigh}
\end{equation}
where $\mb{B}_{pq}$ is the symmetric $2\times2$ matrix whose entries are determined by the subtensor $\cc{C}$:
\begin{equation}
\mb{B}_{pq} = \begin{bmatrix} c_{111}^2+c_{222}^2 & \displaystyle \frac{3}{2}\left(c_{122}c_{222}- c_{111}c_{112}\right) \\[2mm]
\displaystyle \frac{3}{2}\left(c_{122}c_{222}-c_{111}c_{112}\right) & \displaystyle \frac{9}{4}\left(c_{112}^2+c_{122}^2\right) +\frac{3}{2}\left(c_{111}c_{122}+c_{112}c_{222}\right) +\frac14\left(c_{111}^2+c_{222}^2\right)
\end{bmatrix}.
\label{eq:Bmatrix}
\end{equation}

Equation~\eqref{eq:local_rayleigh} gives a direct analog of the local matrix Jacobi problem {in~\eqref{eqn:matdiag}}. Since $\mb{q}(\theta)$ is a unit vector, maximizing $h_{pq}(\theta)$ is equivalent to maximizing the Rayleigh quotient of $\mb{B}_{pq}$. Hence $\max_\theta h_{pq}(\theta)=\lambda_{\max}(\mb{B}_{pq})$, and an optimal rotation angle can be recovered from a dominant eigenvector of $\mb{B}_{pq}$.

The entries of $\mb{B}_{pq}$ also have useful interpretations. When $\theta=0$, $\mb{q}(0)=(1,0)^\top$, so $h_{pq}(0)=(\mb{B}_{pq})_{11}=c_{111}^2+c_{222}^2$. Thus, $(\mb{B}_{pq})_{11}$ is the current superdiagonal energy associated with the pair $(p,q)$, while $\lambda_{\max}(\mb{B}_{pq})$ is the largest superdiagonal energy attainable by applying the optimal rotation.

The off-diagonal entry of $\mb{B}_{pq}$ also connects this local eigendecomposition with the gradient-based pair-selection quantities reviewed in Section~\ref{sec:approaches}. Returning to the global indices $(p,q)$, Equation~\eqref{eq:Bmatrix} gives $(\mb{B}_{pq})_{12}=\frac{3}{2}(a_{pqq}a_{qqq}-a_{ppp}a_{ppq})$. Comparing this expression with~\eqref{eqn:lambda_tensor} yields $\Lambda_{pq}=2(\mb{B}_{pq})_{12}$. Moreover, differentiating the local objective at $\theta=0$ gives $h'_{pq}(0)=-4(\mb{B}_{pq})_{12}=-2\Lambda_{pq}$ (Appendix A).

This formulation provides the basis for a gain-based pair-selection rule. For each pair $(p,q)$, define the objective improvement, or \emph{gain}, as
\begin{equation}
S_{pq}(\cc{A})
=
\lambda_{\max}(\mb{B}_{pq})
-
(\mb{B}_{pq})_{11}.
\label{eq:pair_gain}
\end{equation}
Since $\max_\theta h_{pq}(\theta)=\lambda_{\max}(\mb{B}_{pq})$ and $h_{pq}(0)=(\mb{B}_{pq})_{11}$, $S_{pq}(\cc{A})=\max_\theta h_{pq}(\theta)-h_{pq}(0)$. Because the omitted terms in the full objective are independent of $\theta$, this is also exactly the increase in the full objective in Algorithm~1 obtained by applying the optimal Jacobi rotation associated with the pair $(p,q)$.

We therefore define the \emph{gain-greedy} pair-selection rule by
\begin{equation}
(p^*,q^*)
\in
\operatorname*{arg\,max}_{p<q}S_{pq}(\cc{A})
=
\operatorname*{arg\,max}_{p<q}
\left[
\lambda_{\max}(\mb{B}_{pq})-(\mb{B}_{pq})_{11}
\right].
\label{eq:gain_greedy}
\end{equation}
Thus, gain-greedy selects a pair for which the optimal Jacobi rotation produces the largest increase in the objective.

\subsubsection{Convergence of gain-greedy}
\label{sec:gain_greedy_convergence}

Before stating the convergence result, we recall several notions used in the analysis of Jacobi-type tensor diagonalization \cite{li2019approximate}. For a tensor $\cc{A}$ and fixed pair $(p,q)$, a tensor is \emph{Jacobi diagonal} if $0\in\operatorname*{arg\,max}_{\theta}h_{pq}(\theta)$ for every $p<q$, and is \emph{locally Jacobi diagonal} if $\theta=0$ is a local maximizer of $h_{pq}(\theta)$ for every $p<q$. Because our $h_{pq}$ differs from the full pairwise objective in Algorithm~1 only by terms independent of $\theta$, these definitions are equivalent to those using the full objective.

Following Li, Usevich, and Comon~\cite{li2019approximate}, define $d_{pq}(\cc{A})=a_{ppp}a_{ppq}-a_{pqq}a_{qqq}$. A tensor $\cc{A}$ is \emph{stationary diagonal} if $d_{pq}(\cc{A})=0$ for every $p<q$. Li, Usevich, and Comon show that, for third-order symmetric tensors, the classes of Jacobi diagonal and locally Jacobi diagonal tensors coincide, and that every such tensor is stationary diagonal~\cite[Lemma~3.8]{li2019approximate}.

For convenience, write $S(\cc{A}):=\max_{p<q}S_{pq}(\cc{A})$ for the maximum available gain at $\cc{A}$.

\begin{theorem}
Consider the sequence $\{\cc{A}^{(r)}\}$ generated by Algorithm~1 using the gain-greedy pair-selection rule~\eqref{eq:gain_greedy}. Then $\{\cc{A}^{(r)}\}$ has at least one accumulation point, and every accumulation point $\cc{A}^*$ is Jacobi diagonal, hence locally Jacobi diagonal and stationary diagonal.
\end{theorem}

\begin{proof}

We first establish the existence of an accumulation point for the sequence generated by the gain-greedy rule.  The Bolzano--Weierstrass theorem tells us that every bounded sequence has a convergent subsequence. We have $\|\cc{A}^{(r)}\|_F=\|\cc{A}^{(0)}\|_F$ for all $r$ because each iteration applies an orthogonal transformation in each tensor mode. Thus, $\{\cc{A}^{(r)}\}$ is bounded, and by the Bolzano--Weierstrass theorem it has a convergent subsequence and thereby an accumulation point. That is, there exists a subsequence $\{\cc{A}^{(r_k)}\}$ such that
\[
\cc{A}^{(r_k)}\to\cc{A}^*
\qquad\text{as }k\to\infty.
\]

\medskip
\noindent
Next, we show that $S(\mathcal{A}^{(r)}) \to 0$ as $r \to \infty$.  A direct consequence of Lemma~\ref{lemma:energydec} is that, if $\cc{A}^{(r-1)} = \cc{D}^{(r-1)} + \cc{E}^{(r-1)}$, then $\|\cc{D}^{(r)}\|_F^2 \ge \|\cc{D}^{(r-1)}\|_F^2$. Moreover, in the proof of Lemma~\ref{lemma:energydec}, we showed that at each iteration, only the superdiagonal entries corresponding to the selected pair $(p_r,q_r)$ are changed. Therefore,
\begin{align}
\|\cc{D}^{(r)}\|_F^2 - \|\cc{D}^{(r-1)}\|_F^2
&= \sum_{i=p_r,q_r} (a^{(r)}_{iii})^2 - \sum_{i=p_r,q_r} (a^{(r-1)}_{iii})^2 \nonumber \\
&= \max_{p<q}\left(\lambda_{\max}(\mb{B}_{pq}^{(r-1)}) - (\mb{B}_{pq}^{(r-1)})_{11}\right)\nonumber \\
&= S(\cc{A}^{(r-1)}).
\label{eq:energy_gain}
\end{align}

Since $\|\cc{D}^{(r)}\|_F^2 \ge \|\cc{D}^{(r-1)}\|_F^2$ and $\|\cc{D}^{(r)}\|_F^2 \le \|\cc{A}^{(0)}\|_F^2$ for all $r$, the sequence $\{\|\cc{D}^{(r)}\|_F^2\}$ is non-decreasing and bounded, and therefore converges to a limit. Hence
\[
S(\cc{A}^{(r-1)}) = \|\cc{D}^{(r)}\|_F^2 - \|\cc{D}^{(r-1)}\|_F^2 \to 0
\qquad\text{as } r\to\infty.
\]

\medskip
\noindent
Next, let $\mathcal{A}^*$ be any accumulation point. We show that $S(\mathcal{A}^*)=0$.  For each fixed pair $(p,q)$, $S_{pq}(\cc{A})$ is continuous because the entries of $\mb{B}_{pq}$ are polynomial functions of the entries of $\cc{A}$ and $\lambda_{\max}(\mb{B}_{pq})$ is continuous in the entries of $\mb{B}_{pq}$. Since there are only finitely many index pairs, $S(\cc{A})$ is the pointwise maximum of finitely many continuous functions $S_{pq}(\cc{A})$, and is therefore continuous.

Let $\cc{A}^*$ be an arbitrary accumulation point and let $\{\cc{A}^{(r_k)}\}$ be a subsequence converging to $\cc{A}^*$. Since $S(\cc{A}^{(r)})\to0$, continuity of $S$ gives
\[
S(\cc{A}^*) = \lim_{k\to\infty}S(\cc{A}^{(r_k)}) = 0.
\]

\medskip
\noindent
It remains to show that $S(\mathcal{A}^*)=0$ implies that $\mathcal{A}^*$ is Jacobi diagonal.  For every fixed pair $(p,q)$, $S_{pq}(\cc{A}^*)\ge0$ because, by the Rayleigh quotient characterization, $\lambda_{\max}(\mb{B}_{pq})\ge(\mb{B}_{pq})_{11}$. Since
\[
S(\cc{A}^*)=\max_{p<q}S_{pq}(\cc{A}^*)=0,
\]
it follows that
\[
S_{pq}(\cc{A}^*)=0
\qquad\text{for every }p<q.
\]

Fixing $p,q$, we therefore have $\lambda_{\max}(\mb{B}_{pq})=(\mb{B}_{pq})_{11}$. Since $\lambda_{\max}(\mb{B}_{pq})=\max_\theta h_{pq}(\theta)$ and $(\mb{B}_{pq})_{11}=h_{pq}(0)$, it follows that
\[
h_{pq}(0)=\max_\theta h_{pq}(\theta)
\qquad\text{for every }p<q.
\]
Therefore, $0\in\operatorname*{arg\,max}_{\theta}h_{pq}(\theta)$ for every $p<q$, and $\cc{A}^*$ is Jacobi diagonal. By Lemma~3.8 of Li, Usevich, and Comon~\cite{li2019approximate}, $\cc{A}^*$ is also locally Jacobi diagonal and stationary diagonal.

\end{proof}

\subsection{Numerical experiments}

In this section, we test our proposed method on randomly generated, symmetric $n \times n \times n$ tensors. Our first experiment compares the performance of diagonalization methods for different choices of pairs $(p,q)$ at each iteration. In particular, we compare (i) cyclic selection \texttt{`Cyclic'}, which selects pairwise coordinates one at a time, traversing along the upper triangular of an $n \times n$ matrix, first through columns, then through rows,
(ii)  \texttt{`Jacobi-G'} as described in \eqref{eq:jacobig} and with $\epsilon = \frac{2}{5n}$,
(iii) \texttt{`Jacobi-G-max'} as described in \eqref{eq:jacobigmax},
and (iv) our proposed method, \texttt{`Gain-greedy'}:
\begin{equation}
    (p^*,q^*) = \arg\max_{i < j } \lambda_{\max}(\mb{B}_{ij}) - (\mb{B}_{ij})_{11},
    \label{eq:gain-rule}
\end{equation}
where $B_{pq}$ is as defined in~\eqref{eq:Bmatrix}.

We generate a synthetic third-order tensor $\mathcal{A} \in \mathbb{R}^{n\times n \times n}$ from a diagonally structured tensor and then apply an orthogonal change of basis to each mode. Specifically, we first construct a tensor $\mathcal{D} \in \mathbb{R}^{n \times n \times n}$ whose only nonzero entries lie along the superdiagonal, and with superdiagonal entries sampled uniformly from $\{1, \dots, n^3\}$. We then generate a random Gaussian matrix and use its left singular vectors to obtain a random orthogonal transform matrix $\mb{U}$. Using this transform, we obtain $\mathcal{A}_0 = \mathcal{D} \times_1 \mb{U} \times_2 \mb{U} \times_3 \mb{U}$. We add symmetric noise by generating a tensor with i.i.d.\ Gaussian entries with mean 0 and standard deviation $\sigma$, and then averaging over all permutations of the indices to enforce symmetry. Denoting the resulting symmetrized noise tensor by $\mathcal{N}$, we set $\mathcal{A}=\mathcal{A}_0+n^2\mathcal{N}$. Finally, we normalize $\mathcal{A}$ to have unit Frobenius norm. Code for these numerical experiments can be found at \url{https://github.com/anna-math/tensor-diag-gain-greedy}.

\begin{figure*}[htbp]
\centering

\includegraphics[width=0.70\textwidth]{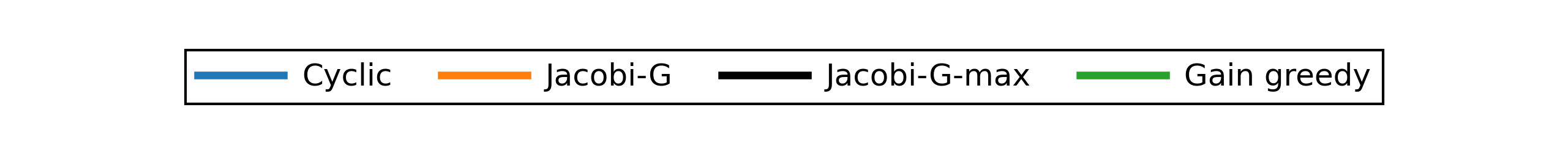}\\[0.5em]

\setlength{\tabcolsep}{2pt}
\renewcommand{\arraystretch}{1}

\begin{tabular}{@{}ccccc@{}}

$\sigma=0.001$ &
$\sigma=0.01$ &
$\sigma=0.1$ &
$\sigma=1$ &
$\sigma=2$
\\[-0.2em]

\includegraphics[width=0.19\textwidth]
{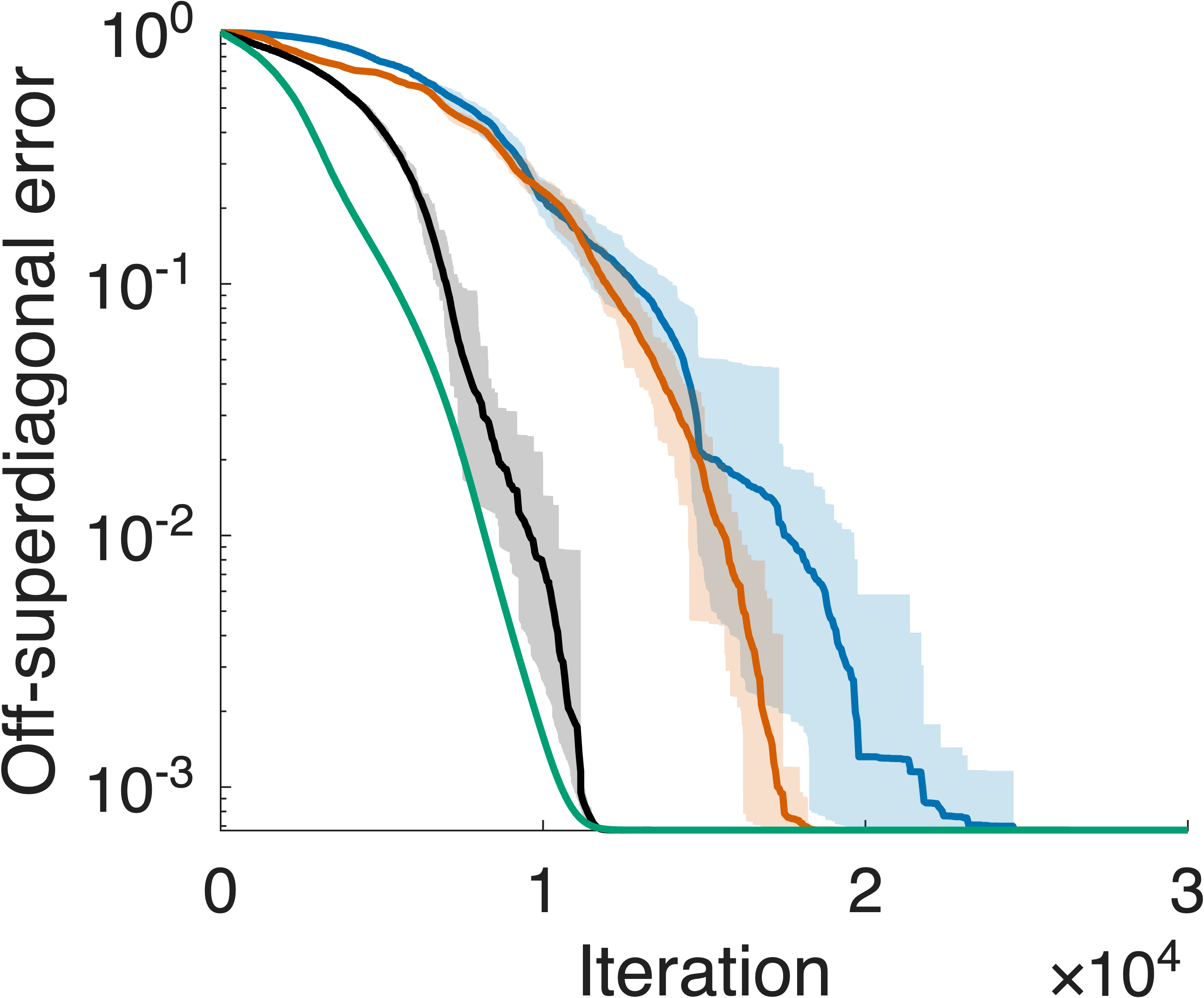}
&
\includegraphics[width=0.19\textwidth]
{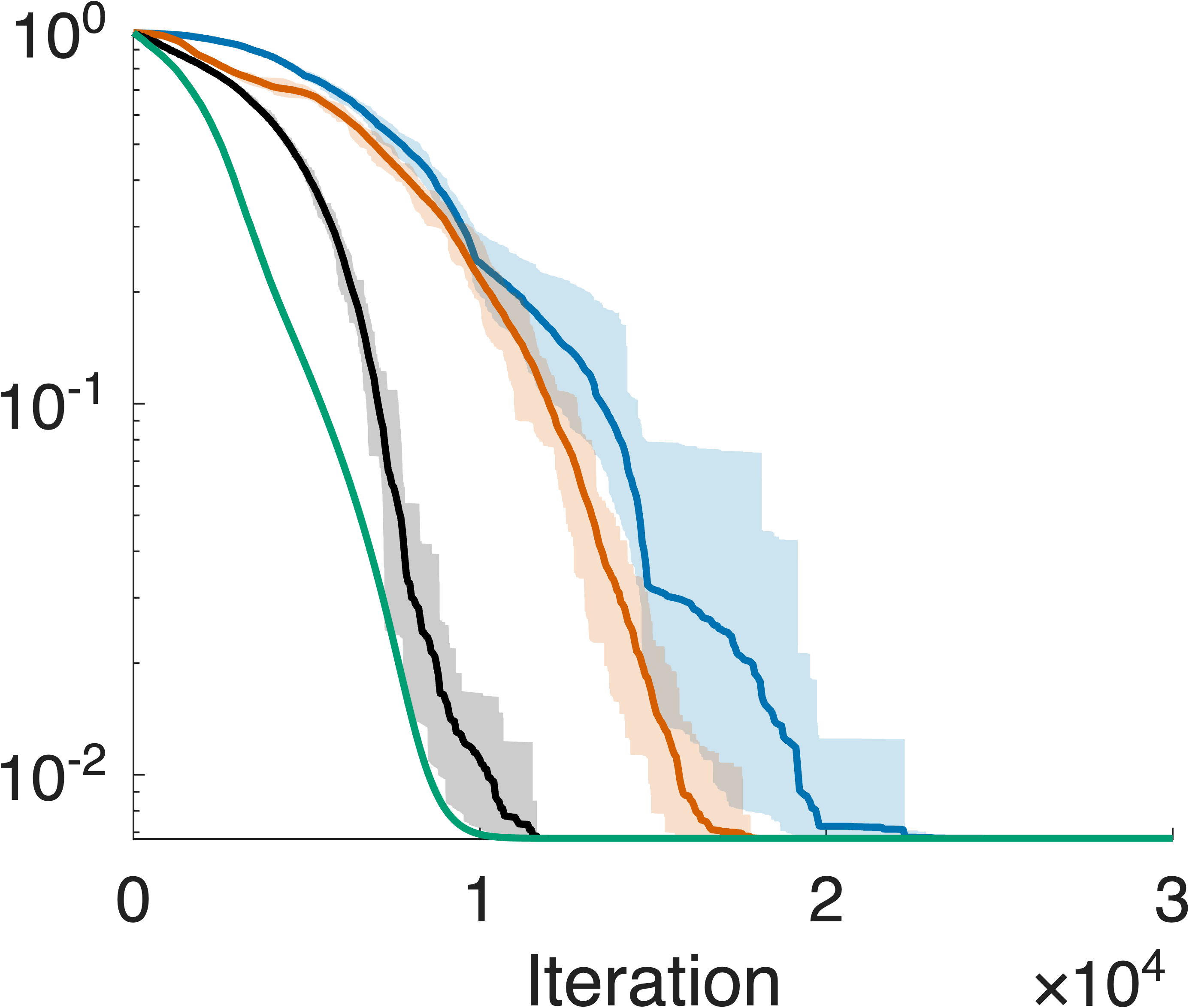}
&
\includegraphics[width=0.19\textwidth]
{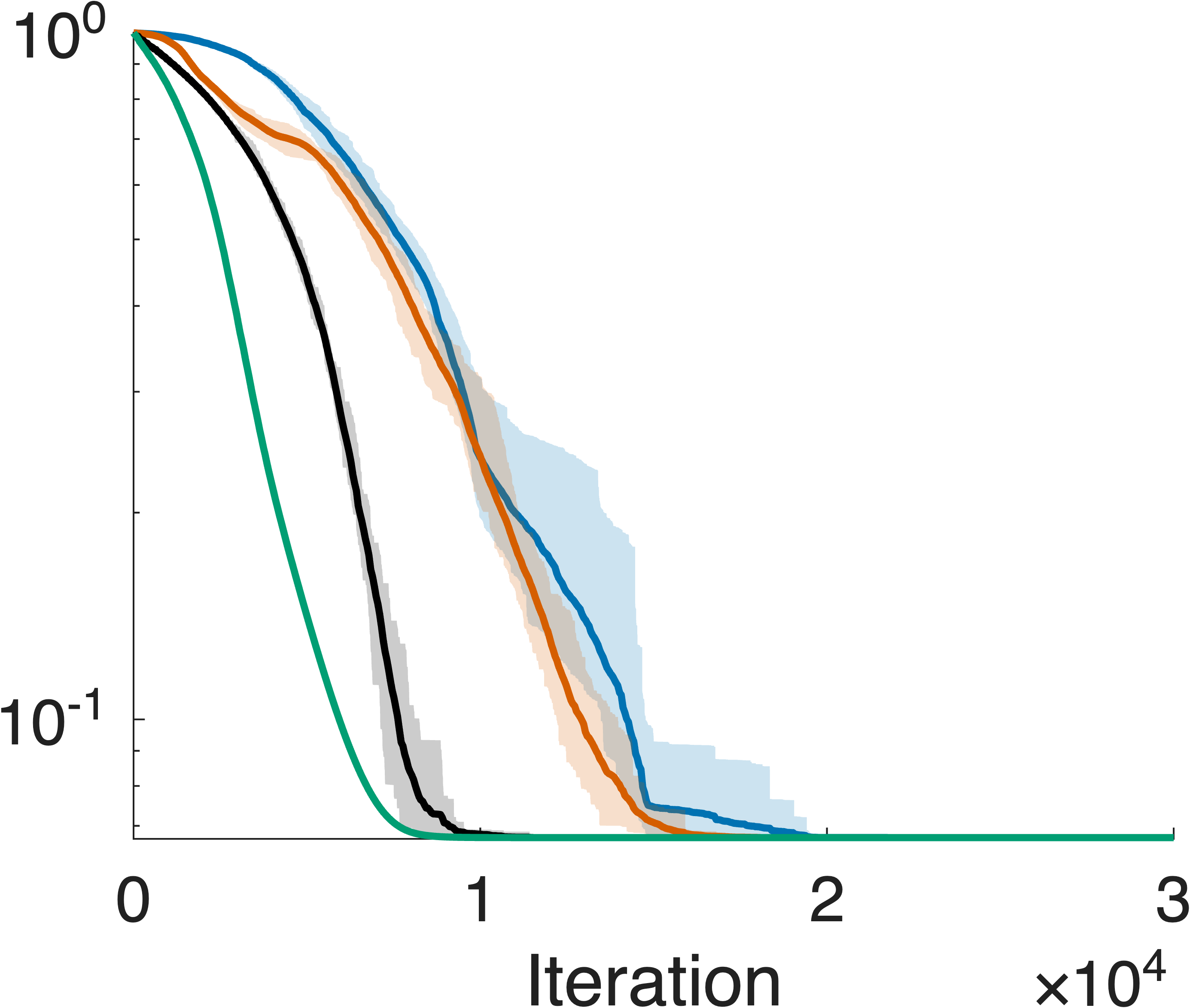}
&
\includegraphics[width=0.19\textwidth]
{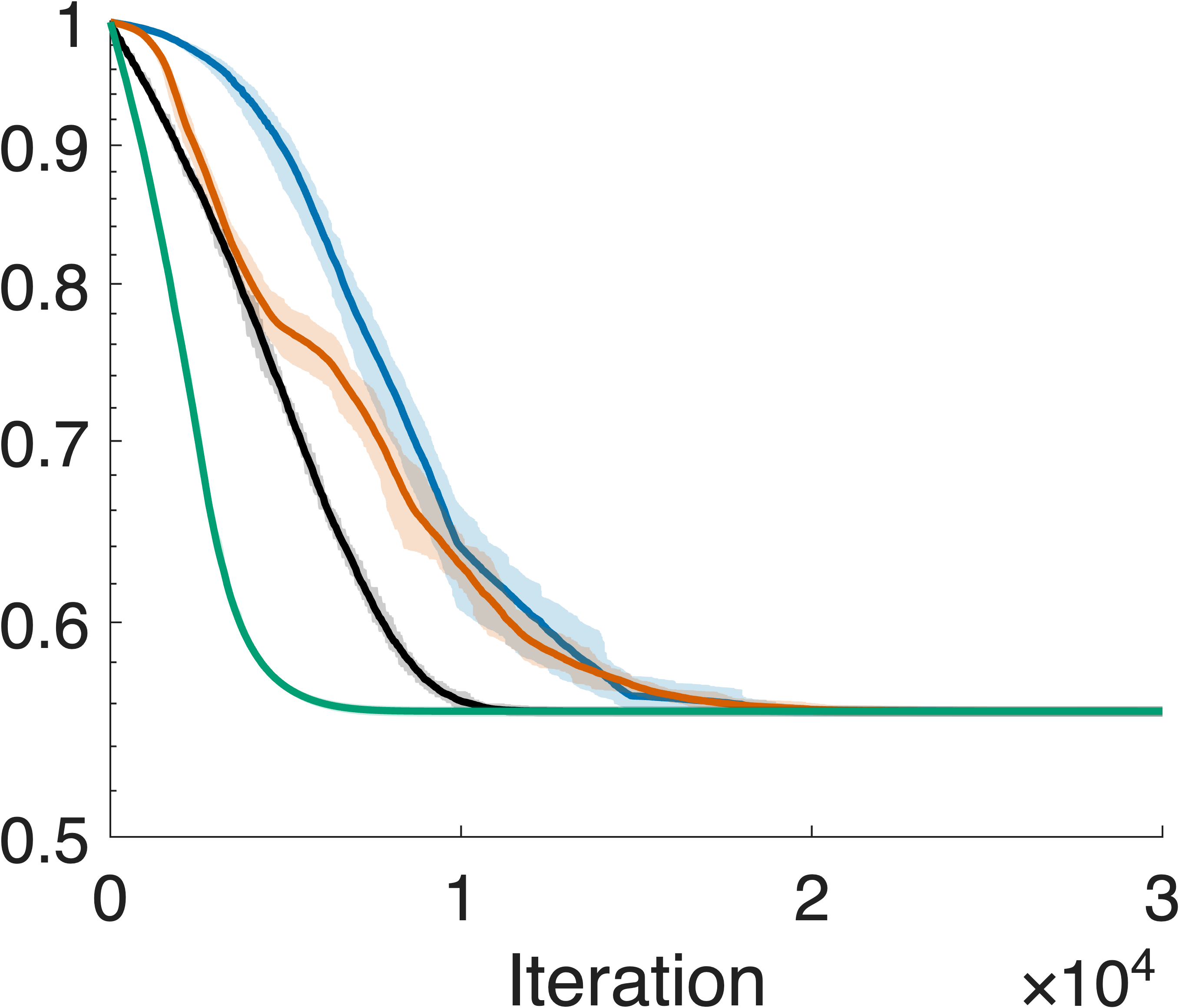}
&
\includegraphics[width=0.19\textwidth]
{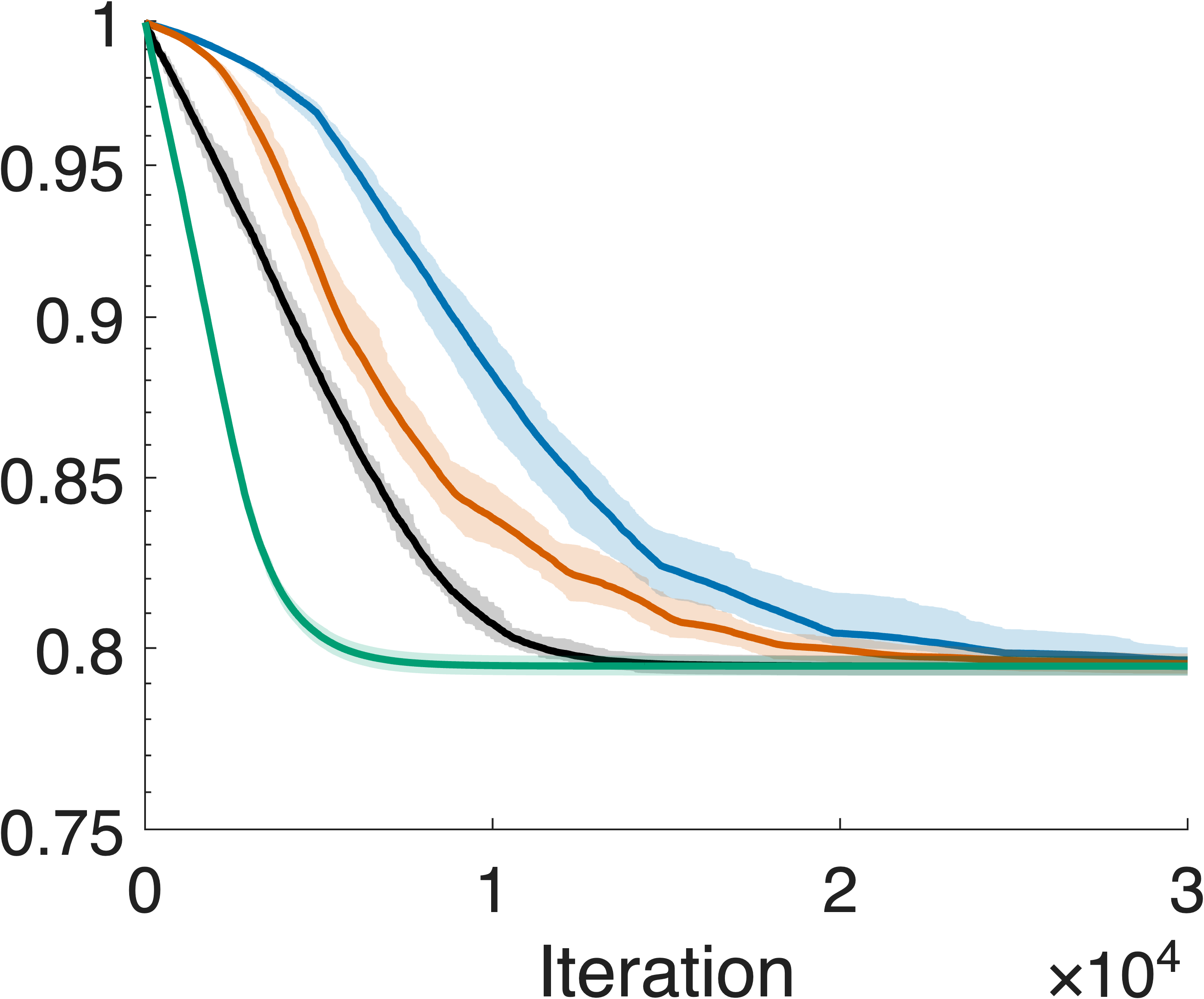}
\\[-0.1em]

\includegraphics[width=0.19\textwidth]
{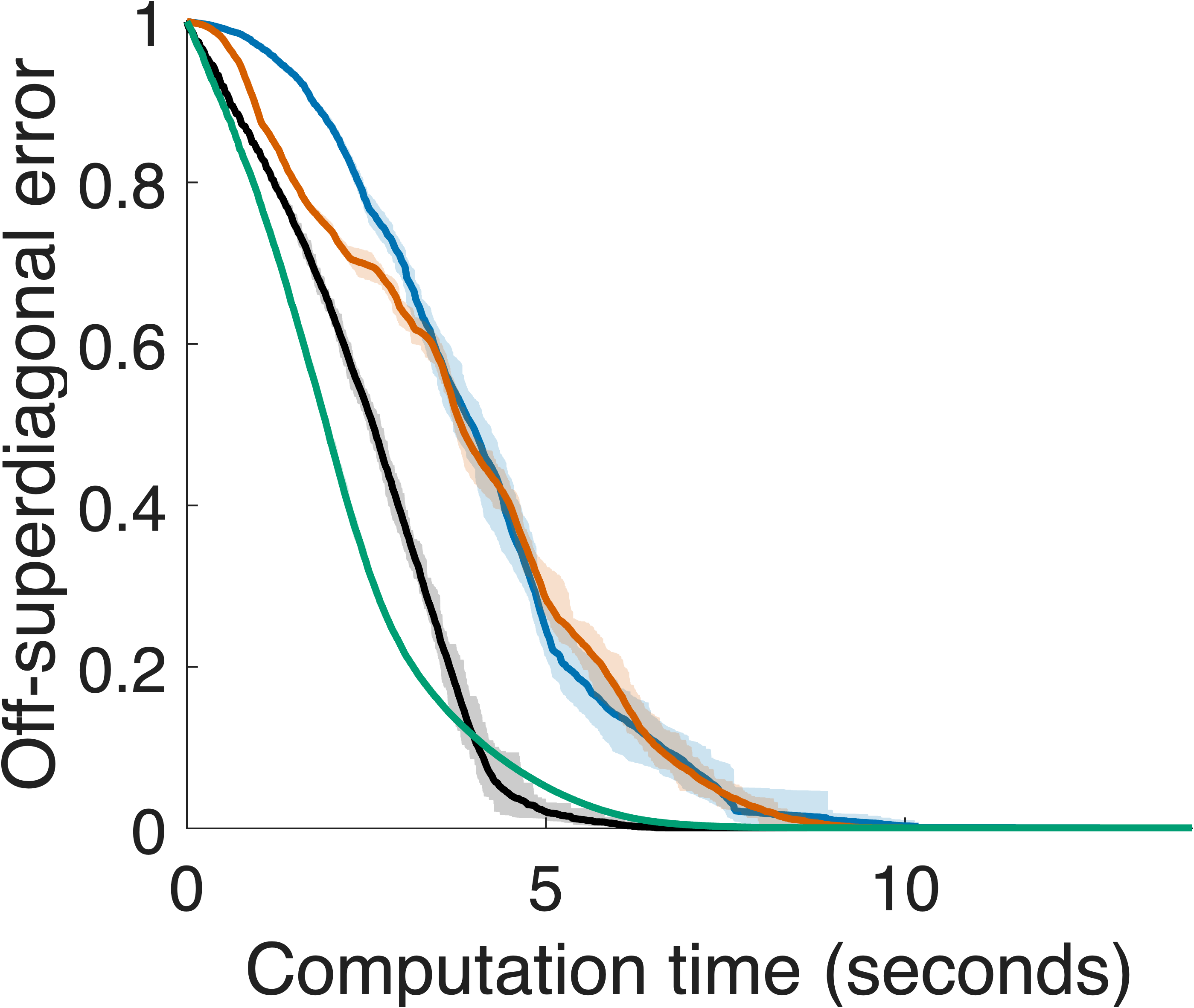}
&
\includegraphics[width=0.19\textwidth]
{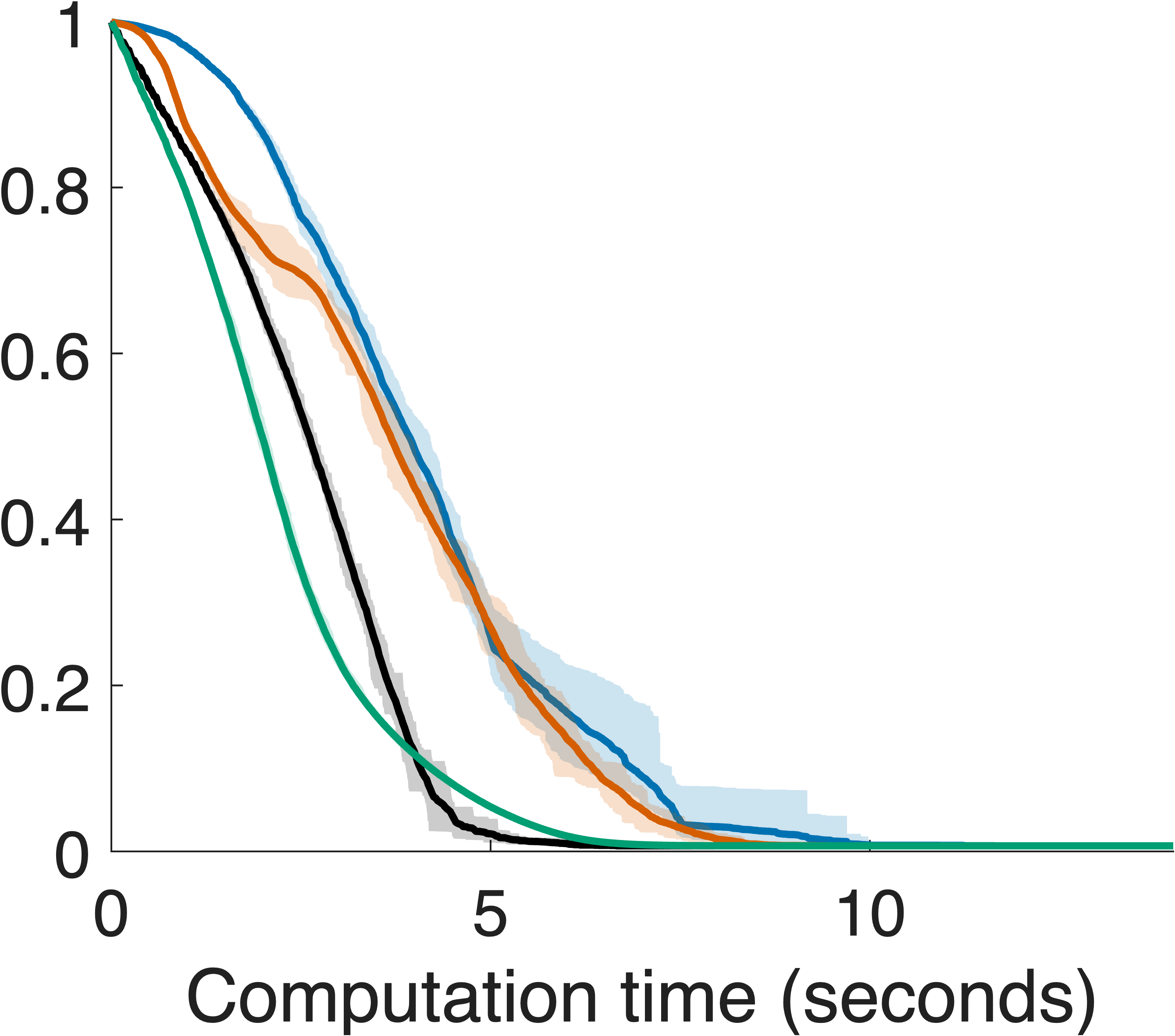}
&
\includegraphics[width=0.19\textwidth]
{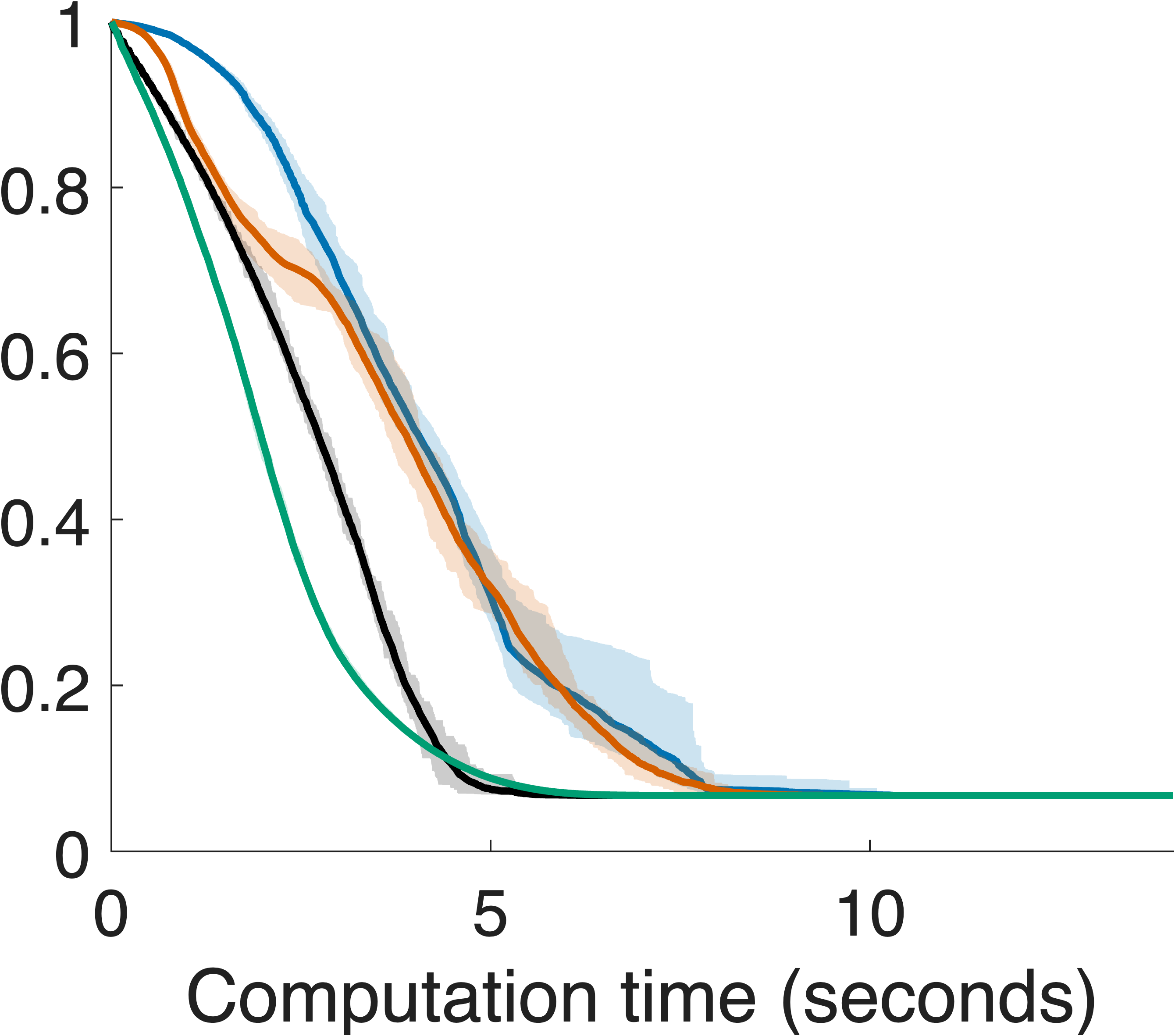}
&
\includegraphics[width=0.19\textwidth]
{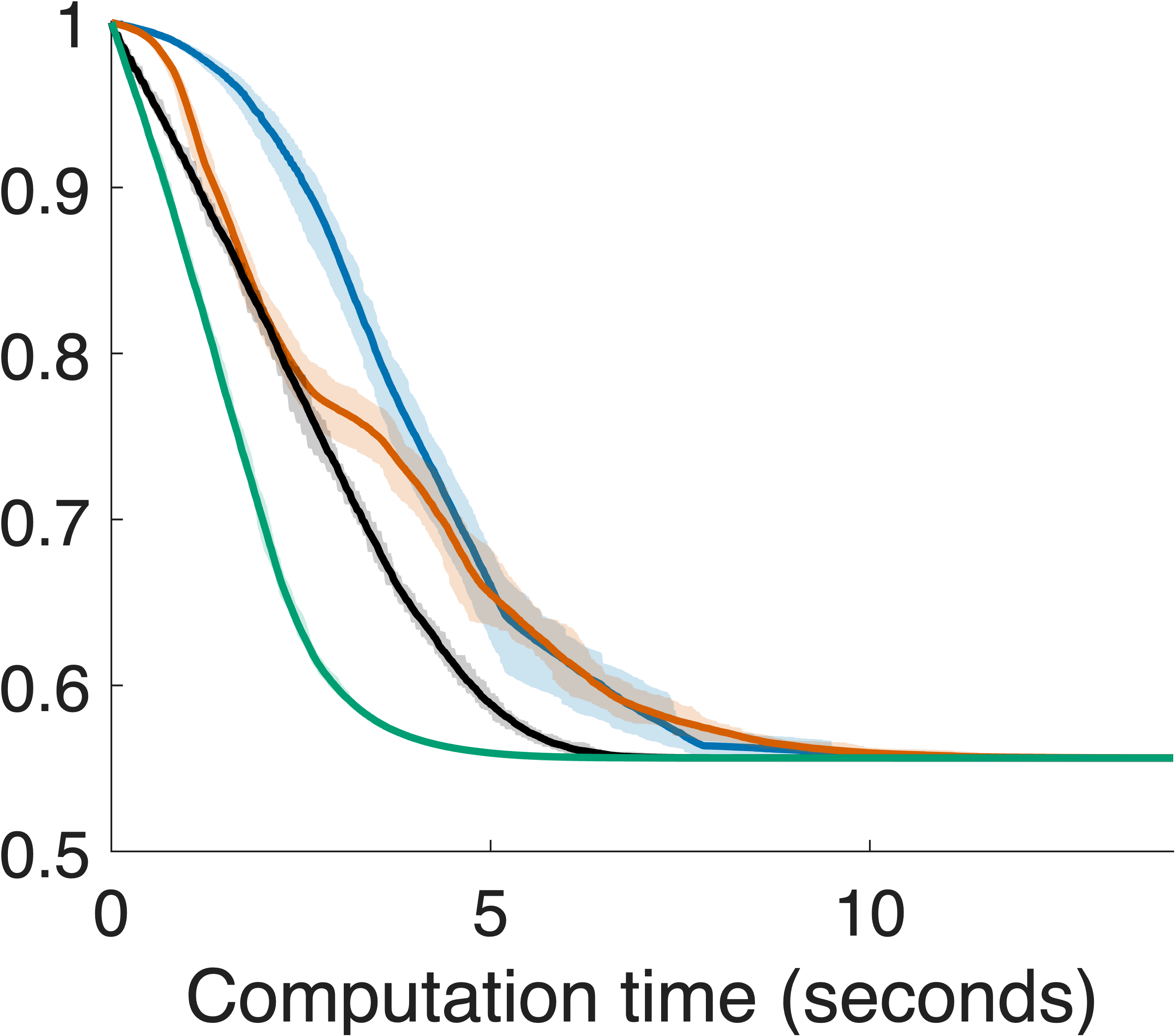}
&
\includegraphics[width=0.19\textwidth]
{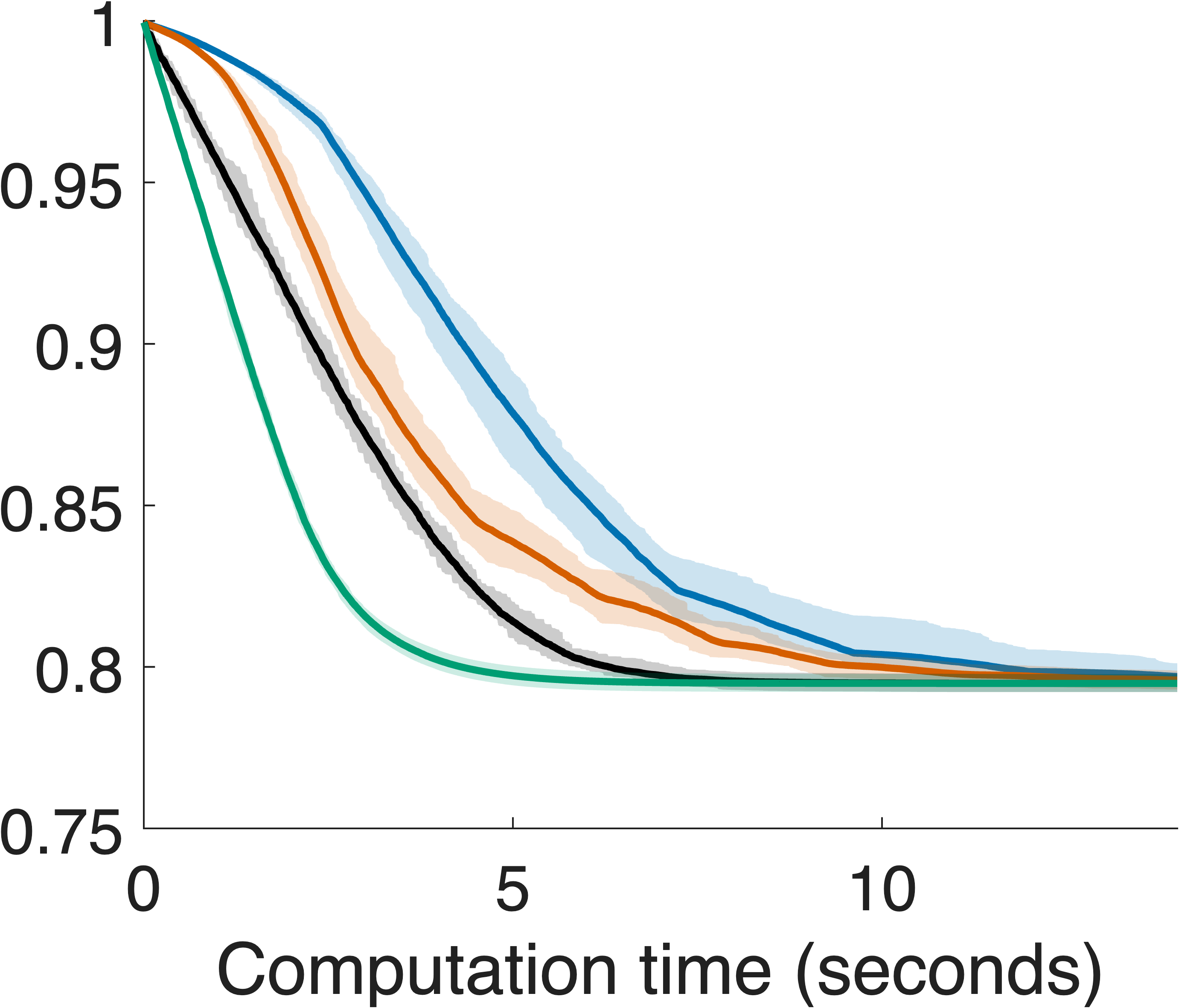}

\end{tabular}

\caption{Comparison of cyclic, Jacobi-G, Jacobi-G-max, and gain-greedy for $n=100$ across noise levels $\sigma=0.001,0.01,0.1,1,$ and $2$. The top row shows iteration versus off-superdiagonal error, and the bottom row shows computation time versus off-superdiagonal error. Solid curves show the mean error over 20 independent noise realizations; shaded regions indicate the range from the minimum to the maximum error across trials.}

\label{fig:noise_progression_n100}
\end{figure*}

Figure~\ref{fig:noise_progression_n100} compares cyclic, Jacobi-G, Jacobi-G-max, and gain-greedy for $n=100$ across noise levels $\sigma\in \{0.001,0.01,0.1,1,2\}$.   For each value of $\sigma$, the underlying diagonal tensor $\mathcal D$ and orthogonal transformation $\mathbf U$ are held fixed across trials, while the noise realization is independently regenerated. The top row shows off-superdiagonal error as a function of iteration, while the bottom row shows off-superdiagonal error as a function of computation time. Solid curves show the mean error over 20 independent noise realizations, and the shaded regions indicate the range from the minimum to the maximum error across trials.

Across all tested noise levels, gain-greedy makes the greatest progress per iteration and reaches the final error regime in fewer iterations than the other pair-selection strategies. The computation-time comparison shows a more gradual change with perturbation level. At low noise, Jacobi-G-max is competitive with, and can outperform, gain-greedy in computation time. As the perturbation increases, this difference diminishes and gain-greedy becomes increasingly favorable; at the largest noise levels tested, it reaches the final error regime substantially sooner. For a fixed noise level, the methods approach similar final error levels, indicating that the primary effect of the pair-selection rule is on the rate of progress rather than the observed attainable error. These results suggest that the advantage of selecting pairs according to their exact achievable gain becomes more pronounced as the tensor moves farther from the exactly diagonalizable setting. Additional experiments in Appendix~A.2 examine the corresponding behavior for $n=50$ and the effect of different sources of randomness on the variability across trials.

\section{Discussion}

The results in Section 4.1 provide a useful way to view the transition from the classical matrix Jacobi method to its tensor analogue. For a symmetric matrix, a Jacobi rotation on a selected pair $(p,q)$ mixes the corresponding rows and columns so that the off-diagonal entries $a_{pq}=a_{qp}$ are reduced to zero and their mass is redistributed to the diagonal entries of the corresponding $2\times2$ block \cite{wilkinson1965algebraic}. For a third-order symmetric tensor, applying the same rotation in all three modes produces a closely related but richer structure. For every frontal slice \(k\notin\{p,q\}\), the first two mode products apply the matrix transformation \(\mb{G}^\top \mb{A}^{[k]}\mb{G}\), and the third mode product leaves that slice unchanged. Thus, these slices undergo the same entry-wise mixing as in a matrix Jacobi step, but with an angle chosen to optimize the tensor objective rather than to annihilate the \((p,q)\) entry of the individual slice; this structure is illustrated in Figure 1. For the \(p\)th and \(q\)th slices, the same within-slice row and column mixing occurs, followed by an additional rotation that mixes the two slices with one another through the third mode, as shown in Figure 2. In this sense, the tensor transformation extends the matrix Jacobi picture by adding a coupled rotation across the \(p\) and \(q\) slices. Lemmas 1 and 2 make this structure explicit and provide a direct way to track how mass is redistributed among tensor entries and between the superdiagonal and off-superdiagonal components. This accounting also yields a direct proof of the monotonic non-increase in off-superdiagonal energy under an optimal Jacobi rotation.

A similar connection with the matrix Jacobi method appears in the choice of rotation pairs. In the classical method, greedy strategies choose a pivot based on the size of the current off-diagonal entries, while cyclic strategies avoid searching over all possible pairs \cite{DemmelNLA1997,wilkinson1965algebraic}. For tensors, there is no single off-superdiagonal entry whose magnitude naturally determines the best pair. Jacobi-G and Jacobi-G-max instead choose pairs using first-order information from the objective. In the third-order symmetric setting considered here, the local problem for a fixed pair can be solved exactly through the matrix \(\mb{B}_{pq}\). We use this fact to develop a new pair-selection strategy, which we call gain-greedy. Rather than using the exact local optimization only to determine the rotation angle after a pair has been selected, gain-greedy also uses the resulting optimal objective value to select the pair itself. Specifically, we define
\[
S_{pq}(\cc{A})=\lambda_{\max}(\mb{B}_{pq})-(\mb{B}_{pq})_{11},
\]
and select the pair with the largest available gain. The main distinction from Jacobi-G and Jacobi-G-max is therefore that gain-greedy uses the full optimized change in the objective rather than first-order information at the current iterate. In this way, gain-greedy extends the greedy idea of the classical Jacobi method to the tensor setting by choosing the pair according to the largest achievable improvement. The movement-of-mass results and the gain-greedy strategy therefore address two related parts of the tensor Jacobi problem: what a rotation does to the tensor, and how to choose which rotation to perform.

For gain-greedy, we also show that the maximum available gain tends to zero and that every accumulation point is Jacobi diagonal, and therefore locally Jacobi diagonal and stationary diagonal. In particular, if the iteration approaches an accumulation point, there is no remaining pair for which an optimal Jacobi rotation can increase the objective. This does not show that the full sequence converges, and it would be interesting to investigate whether stronger convergence results can be obtained for gain-greedy.

The numerical experiments suggest that selecting pairs according to exact achievable gain can substantially improve the progress made per Jacobi iteration. Across the tested perturbation levels, gain-greedy reaches the final error regime in fewer iterations than cyclic selection, Jacobi-G, and Jacobi-G-max. Its relative computational performance depends more strongly on the perturbation level. Jacobi-G-max remains competitive at low noise, while gain-greedy becomes increasingly favorable as the perturbation increases. This behavior is consistent with the distinction between the two selection criteria: Jacobi-G-max ranks pairs using first-order information at the current iterate, whereas gain-greedy uses the full objective improvement available after optimizing the rotation angle. The numerical results suggest that this additional information may become more useful farther from the exactly diagonalizable setting, where the initial derivative may be a less effective proxy for the gain attainable over a finite rotation. We emphasize that this is an empirical observation rather than a consequence of the convergence analysis.

The supplementary experiments also help clarify where the variability across trials comes from. When the diagonal tensor, orthogonal transformation, and noise realization are all fixed, repeated runs produce essentially the same error trajectories. When all three are regenerated, the spread across trials is substantially larger (Figure \ref{fig:appendix_fixed_vs_baseline_n100}). This suggests that much of the observed variability reflects differences among the generated test tensors rather than variability in repeated runs of the algorithms themselves. Gain-greedy still requires evaluating the gain over all candidate pairs, so reducing the cost of this search remains an important direction for future work. Threshold-based or randomized pair selection, as well as parallel evaluation of candidate-pair gains, may provide ways to reduce this cost.

Although we focus here on third-order real symmetric tensors, the same gain-based idea may also be useful for other Jacobi-type diagonalization problems. Usevich, Li, and Comon \cite{usevich2020approximate} showed that for a broader class of matrix and tensor objectives, the fixed-pair optimization can be written in terms of a low-dimensional symmetric matrix $\Gamma$, with the optimal rotation determined by its leading eigenvector. When this local problem can be solved explicitly, one could similarly compare the objective improvement available from different pairs before choosing the next rotation. Extending gain-based pair selection to these settings, and understanding its computational cost and convergence behavior, would be a natural direction for future work.

\section*{Declaration of generative AI and AI-assisted technologies in the manuscript preparation process.}
During the preparation of this work, the author(s) used ChatGPT to generate Figures 1 and 2 and for copy editing purposes. After using this tool/service, the author(s) reviewed and edited the content as needed and take(s) full responsibility for the content of the published article.

\section*{Acknowledgments}
A.M. was partially supported by the Rose Hills Innovator Fellowship, Simons Grant MPS-TSM-00014026 and NSF DMS-2606335.

\bibliographystyle{plain}
\bibliography{refs}

\appendix

\setcounter{figure}{0}
\renewcommand{\thefigure}{A\arabic{figure}}

\section{Appendix}
\subsection{Connecting gradient and gain criteria}
\label{app:hprime}

Here, we derive the relationship between the derivative of the local objective $h_{ij}(\theta)$, the gradient-based quantity $\Lambda_{ij}$, and the off-diagonal entry of $\mb{B}_{ij}$.

Fix a pair $i<j$ and let
\[ \widetilde{\mathcal{A}}(\theta) = \mathcal{A} \times_1 \mb{G}(i,j,\theta)^\top \times_2 \mb{G}(i,j,\theta)^\top \times_3 \mb{G}(i,j,\theta)^\top, \]
with entries $\tilde{a}_{klm}(\theta)$. Let $c=\cos\theta$ and $s=\sin\theta$. As in Section 4.2, the $\theta$-dependent part of the objective is
\[ h_{ij}(\theta) = \tilde{a}_{iii}(\theta)^2+\tilde{a}_{jjj}(\theta)^2. \]

Therefore,
\[ h'_{ij}(\theta) = 2\widetilde{a}_{iii}(\theta)\widetilde{a}'_{iii}(\theta) + 2\widetilde{a}_{jjj}(\theta)\widetilde{a}'_{jjj}(\theta). \]

Lemma 2, parts 3(h) and 3(i), with $p=i$ and $q=j$, give the two affected superdiagonal entries as
\[ \widetilde{a}_{iii}(\theta) = c^3 a_{iii} + 3c^2s\,a_{iij} + 3cs^2\,a_{ijj} + s^3 a_{jjj}, \]
and
\[ \widetilde{a}_{jjj}(\theta) = -s^3 a_{iii} + 3cs^2\,a_{iij} - 3c^2s\,a_{ijj} + c^3 a_{jjj}. \]

Since $c(0)=1, s(0)=0,c'(0)=0,\ s'(0)=1$, we obtain
\[ \widetilde{a}'_{iii}(0)=3a_{iij}, \qquad \widetilde{a}'_{jjj}(0)=-3a_{ijj}, \]
\[ \widetilde{a}_{iii}(0)=a_{iii}, \qquad \widetilde{a}_{jjj}(0)=a_{jjj}. \]
Hence,
\[ \begin{aligned} h'_{ij}(0) &= 2a_{iii}(3a_{iij}) + 2a_{jjj}(-3a_{ijj}) \\ &= 6a_{iii}a_{iij} - 6a_{ijj}a_{jjj}. \end{aligned} \]

From Equation~\eqref{eqn:lambda_tensor}, $\Lambda_{ij}=3(a_{ijj}a_{jjj}-a_{iii}a_{iij})$, and therefore $h'_{ij}(0)=-2\Lambda_{ij}$. From the definition of $\mb{B}_{ij}$ in Equation \eqref{eq:Bmatrix}, $(\mb{B}_{ij})_{12}=\frac{3}{2}(a_{ijj}a_{jjj} -a_{iii}a_{iij})$, hence
\[
h'_{ij}(0)=-2\Lambda_{ij}=-4(\mb{B}_{ij})_{12}.
\]

\subsection{Additional numerical experiments}
\label{app:additional_numerics}

\begin{figure*}[htbp]
\centering

\includegraphics[width=0.70\textwidth]{figs_final/legend_only.png}\\[0.5em]

\setlength{\tabcolsep}{2pt}
\renewcommand{\arraystretch}{1}

\begin{tabular}{@{}ccccc@{}}

$\sigma=0.001$ &
$\sigma=0.01$ &
$\sigma=0.1$ &
$\sigma=1$ &
$\sigma=2$
\\[-0.2em]

\includegraphics[width=0.19\textwidth]
{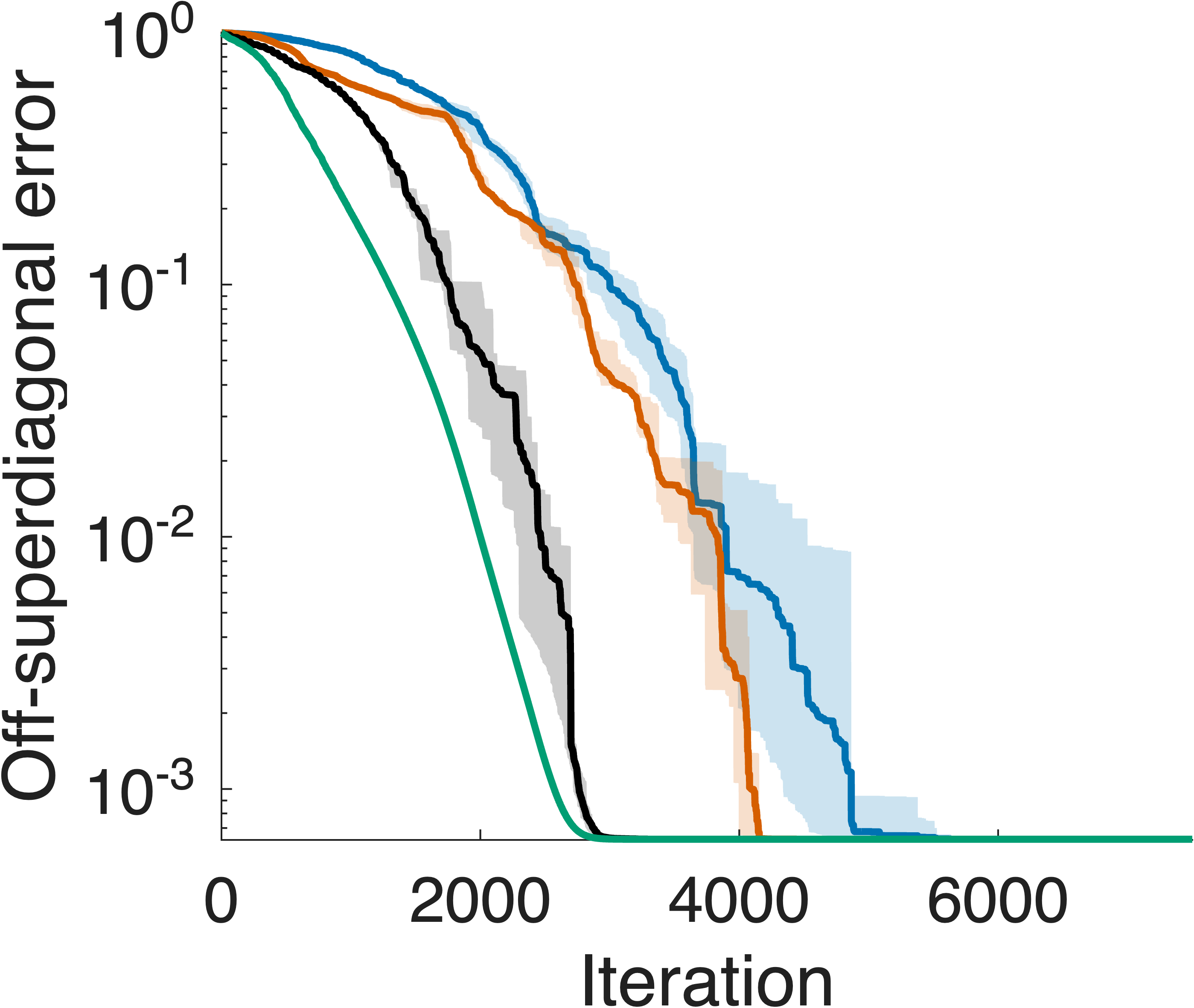}
&
\includegraphics[width=0.19\textwidth]
{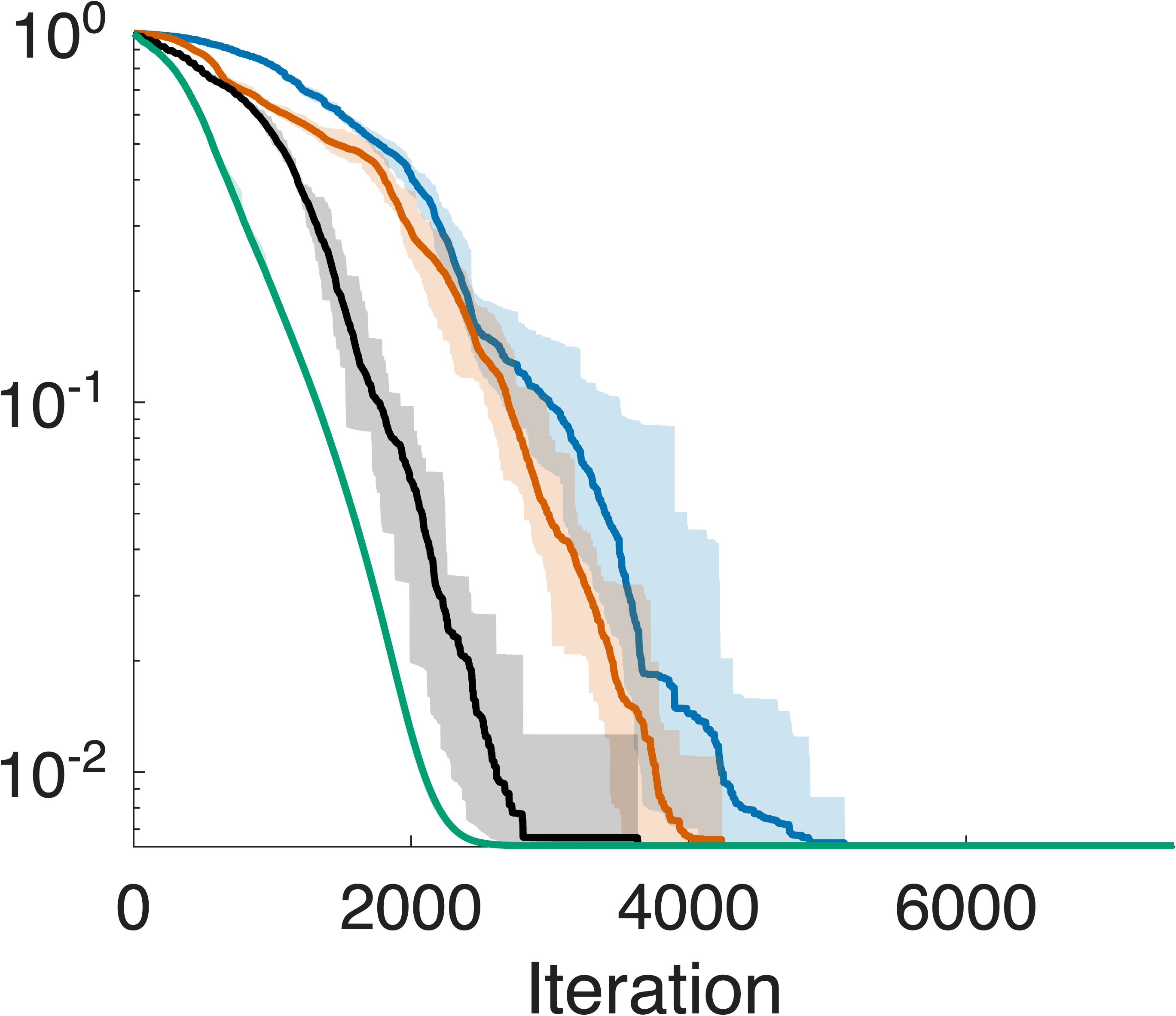}
&
\includegraphics[width=0.19\textwidth]
{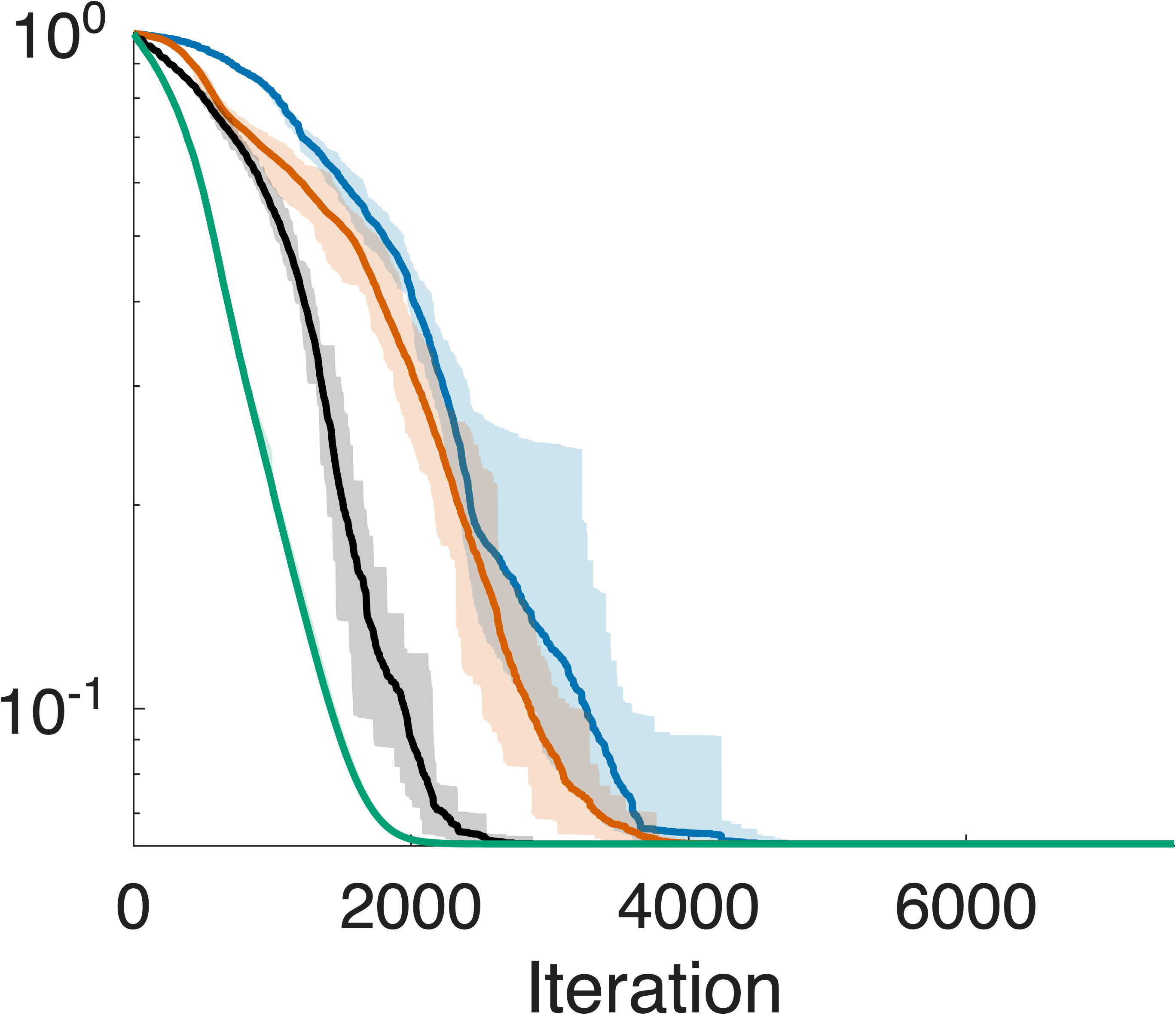}
&
\includegraphics[width=0.19\textwidth]
{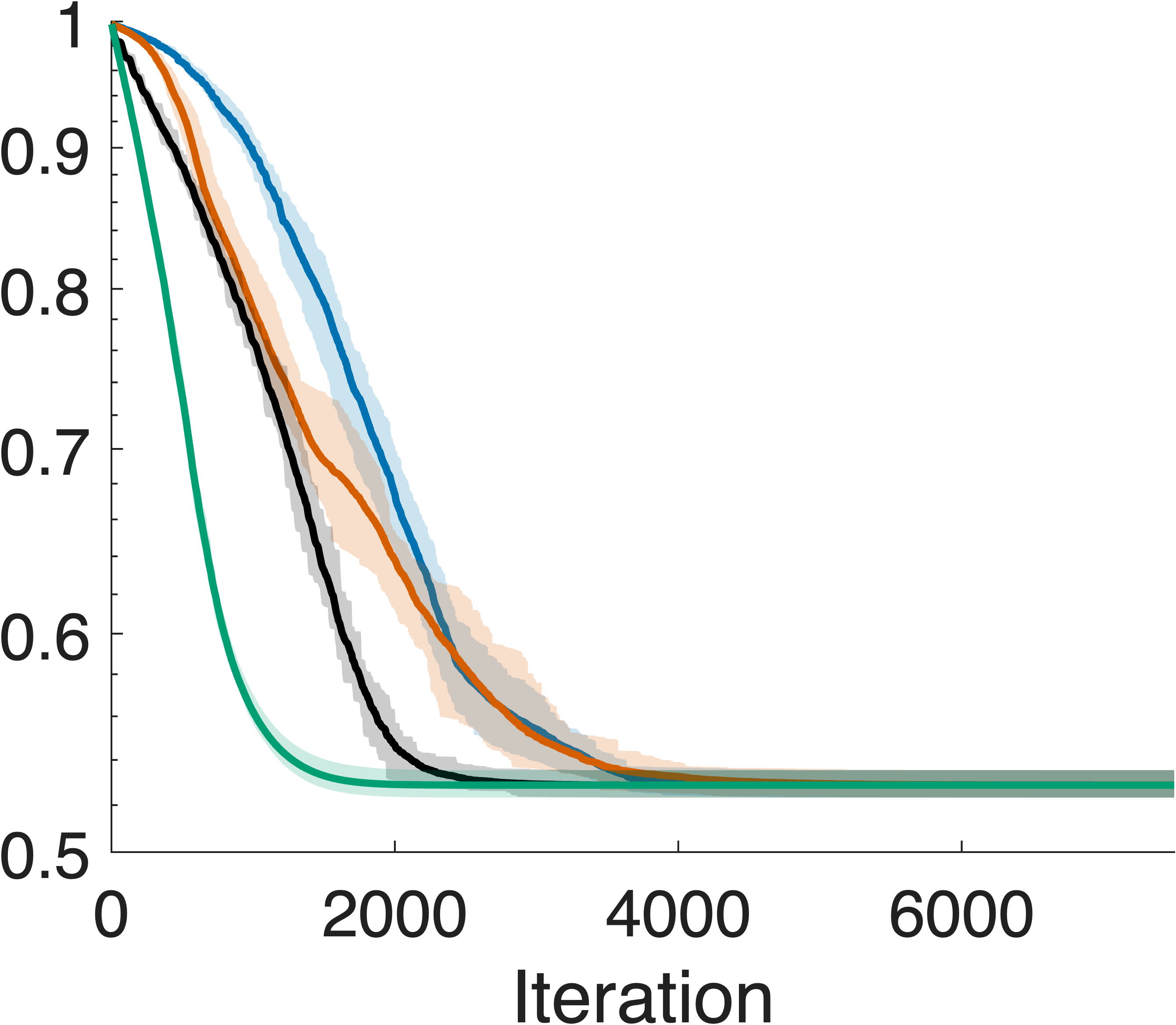}
&
\includegraphics[width=0.19\textwidth]
{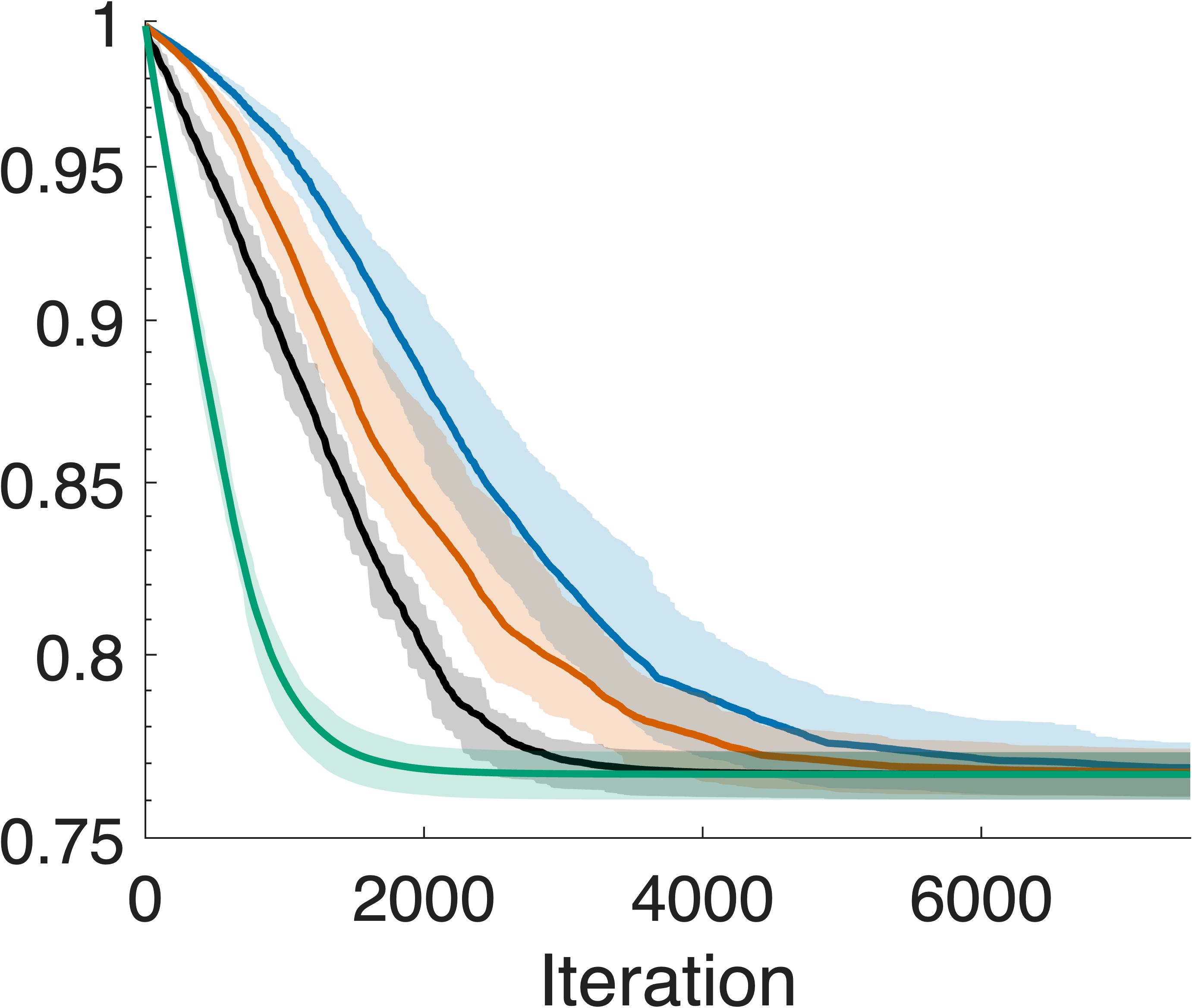}
\\[-0.1em]

\includegraphics[width=0.19\textwidth]
{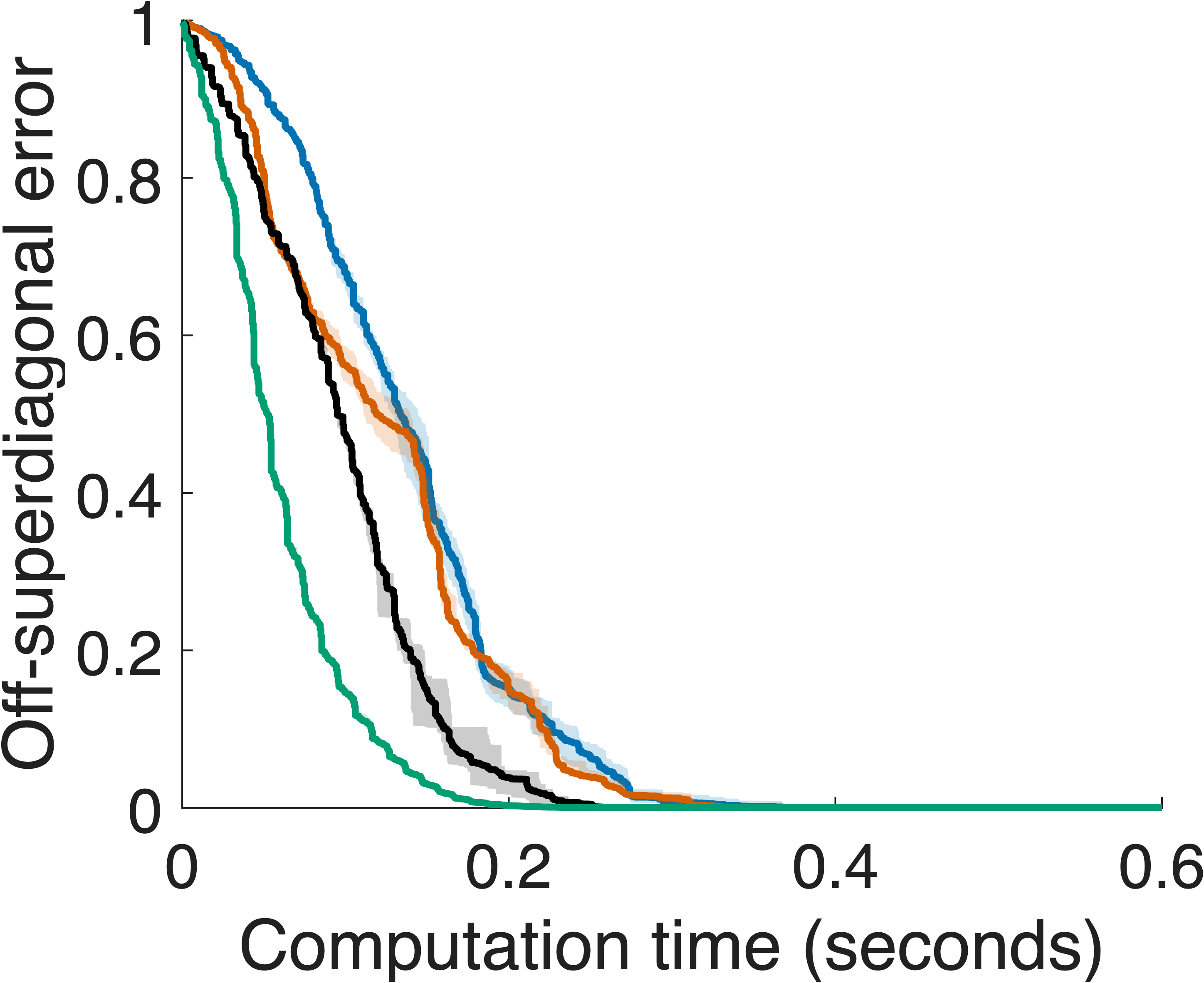}
&
\includegraphics[width=0.19\textwidth]
{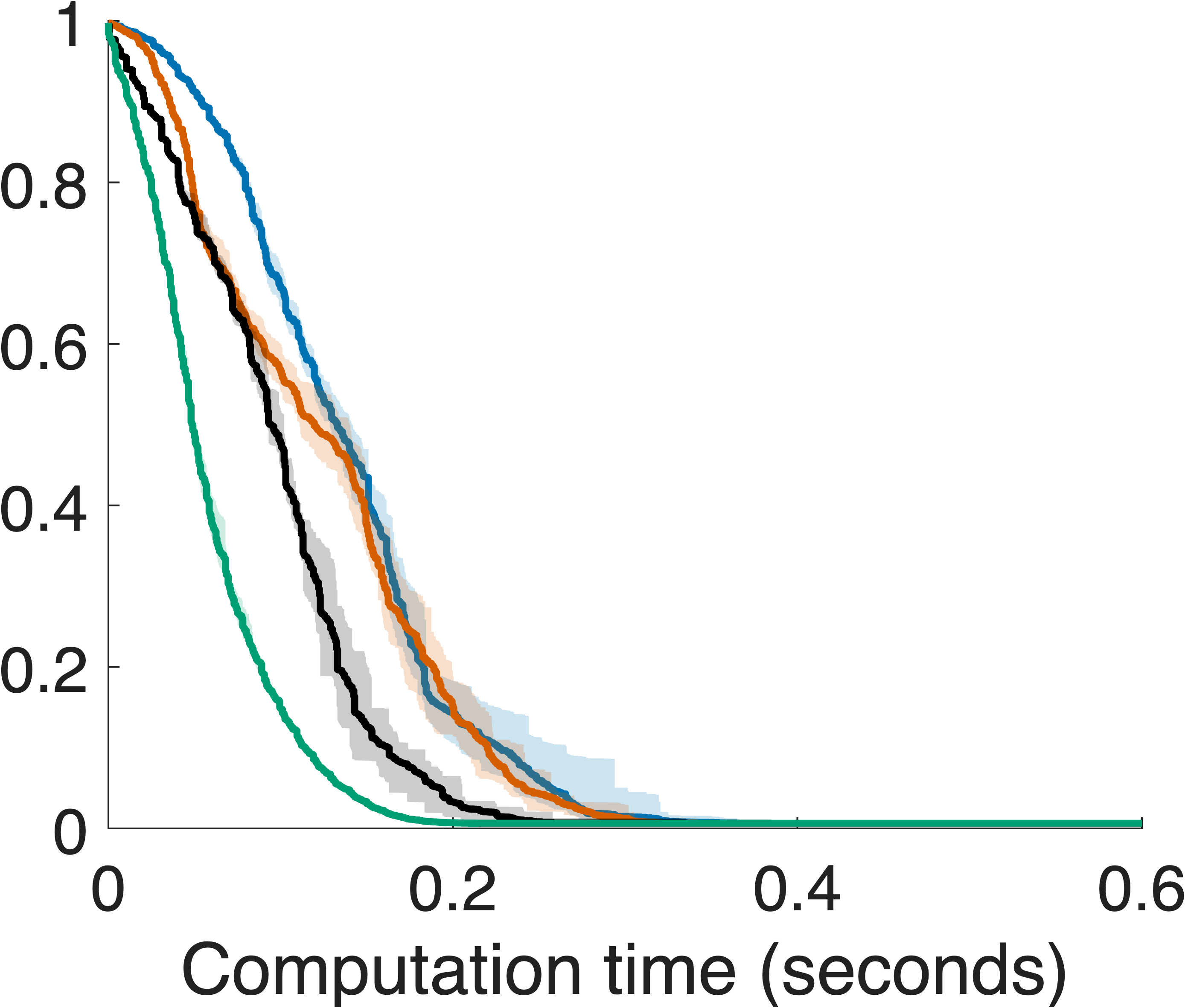}
&
\includegraphics[width=0.19\textwidth]
{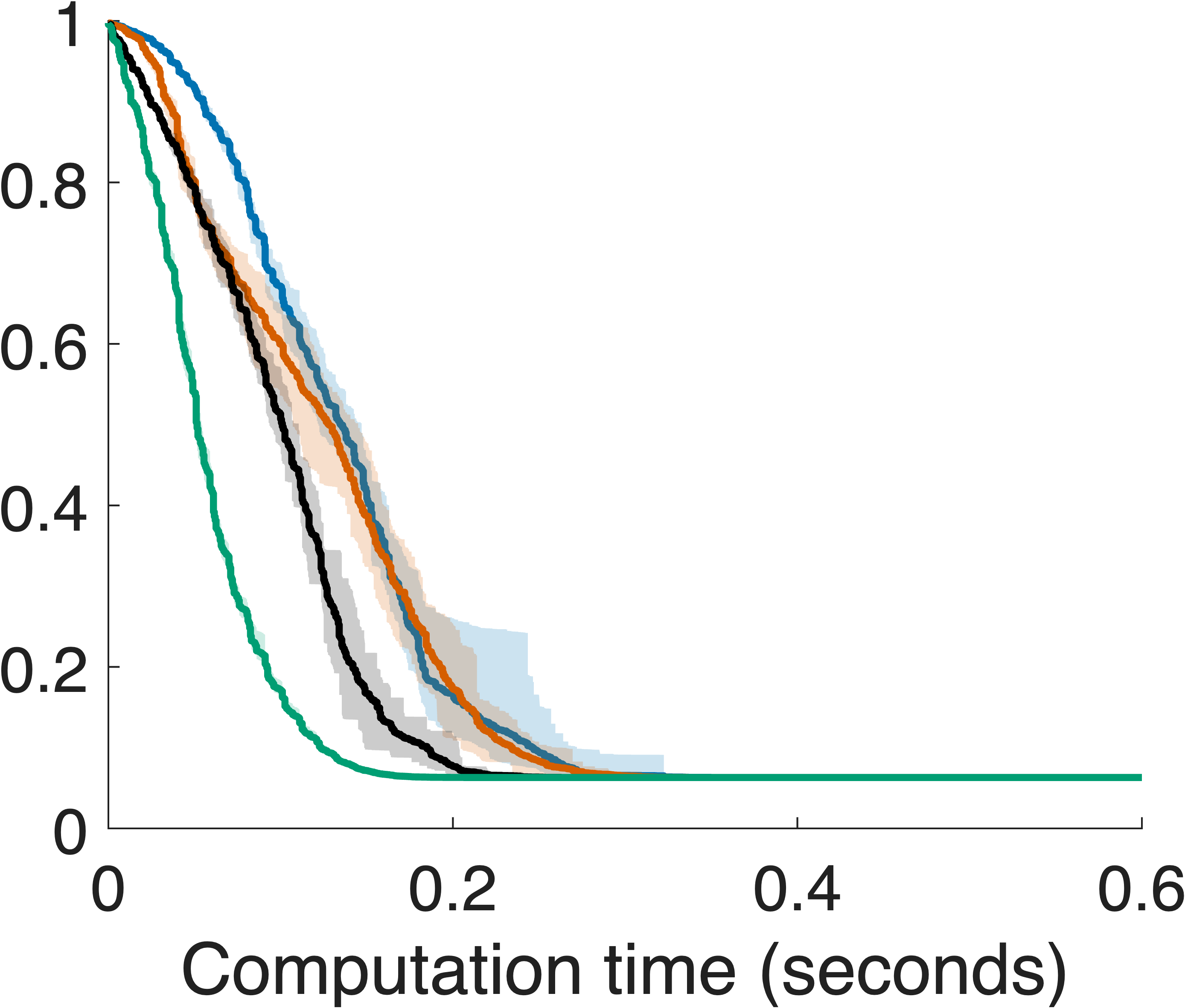}
&
\includegraphics[width=0.19\textwidth]
{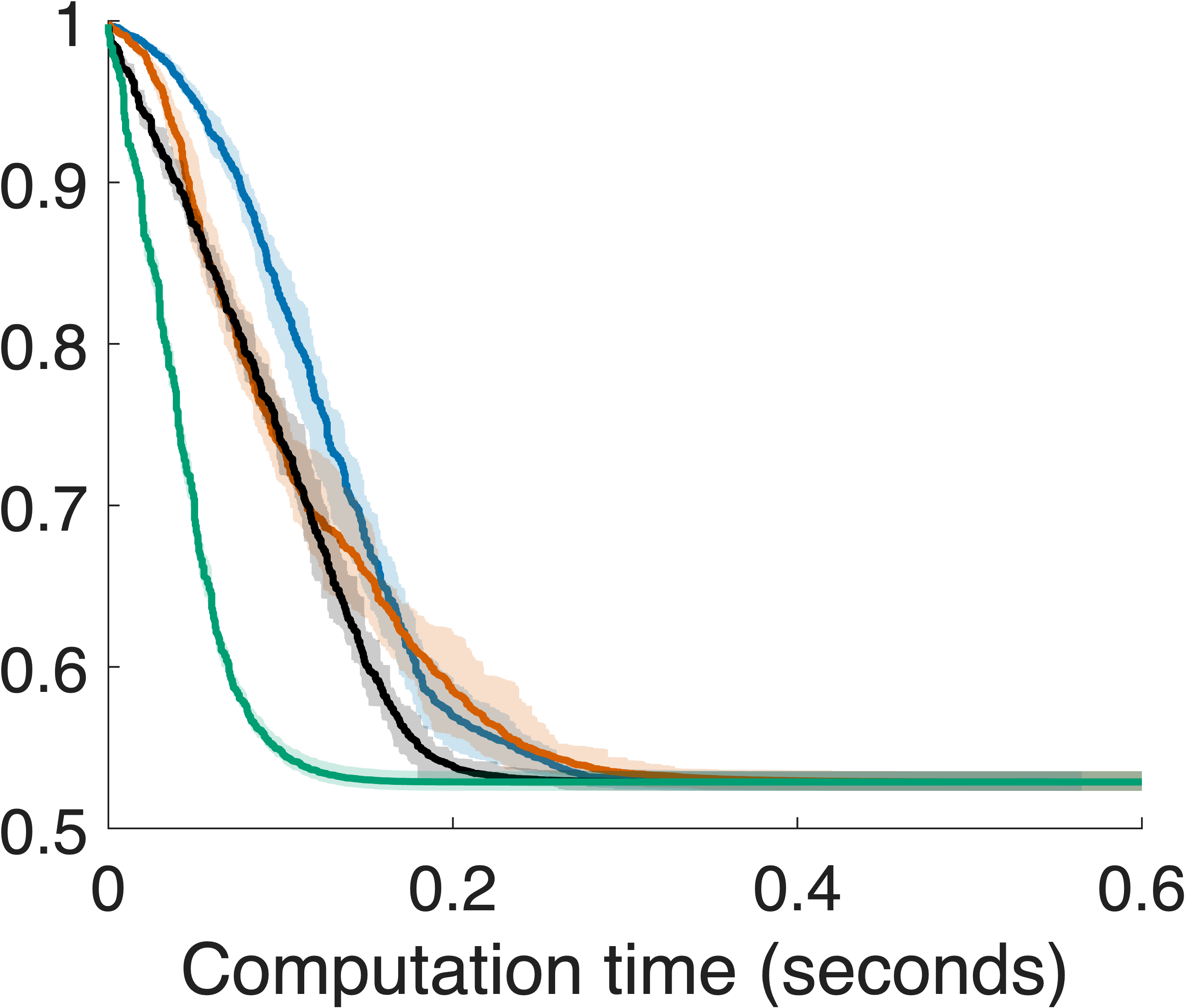}
&
\includegraphics[width=0.19\textwidth]
{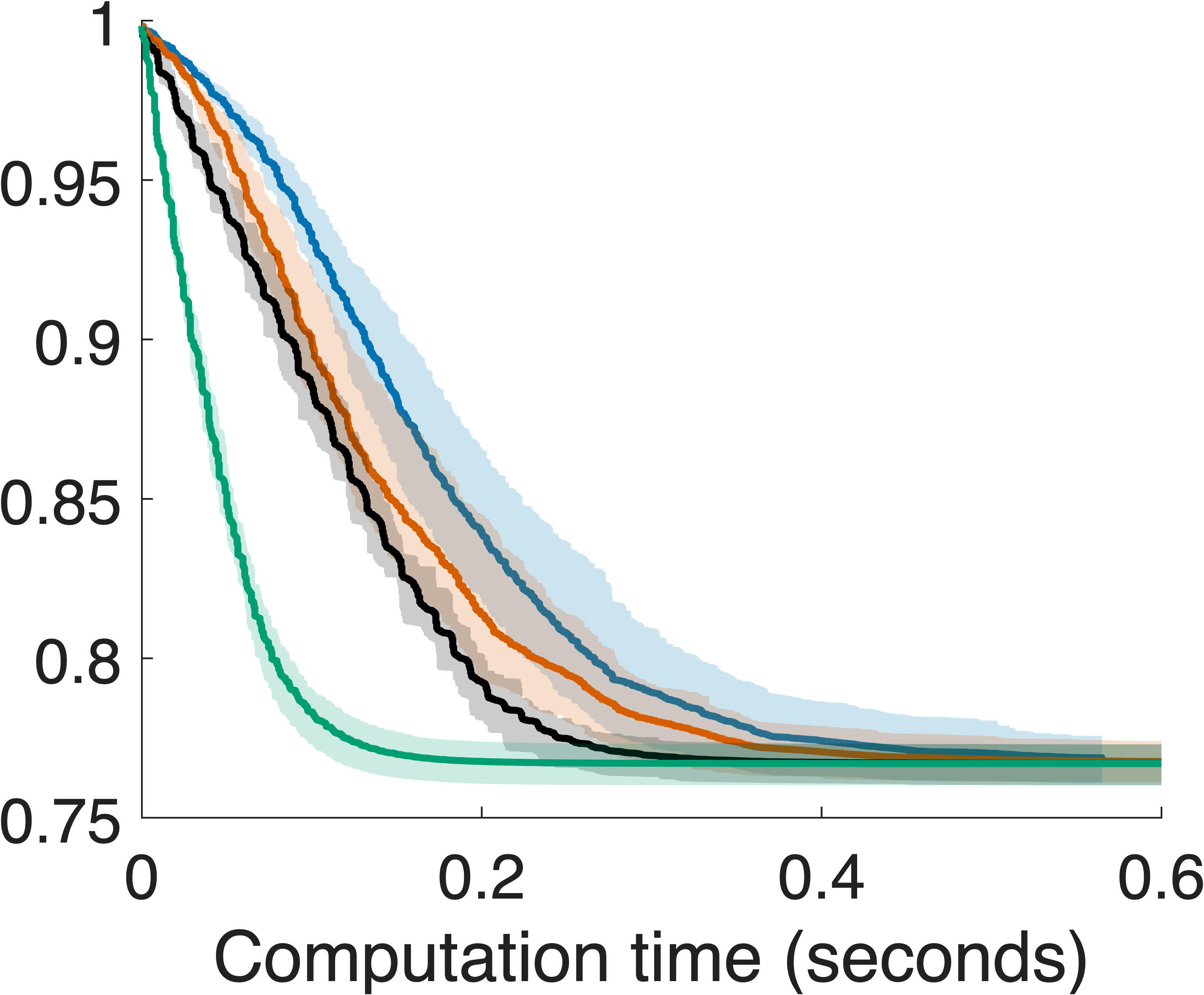}

\end{tabular}

\caption{Comparison of cyclic, Jacobi-G, Jacobi-G-max, and gain-greedy for $n=50$ across noise levels $\sigma=0.001,0.01,0.1,1,$ and $2$. The top row shows iteration versus off-superdiagonal error, and the bottom row shows computation time versus off-superdiagonal error. Solid curves show the mean error over 20 independent noise realizations; shaded regions indicate the range from the minimum to the maximum error across trials.}
\label{fig:appendix_randnoise_n50}
\end{figure*}

Figure~\ref{fig:appendix_randnoise_n50} shows experiments for $n=50$ across the same range of noise levels considered for $n=100$ in the main text. The overall behavior is similar across the two dimensions. In particular, gain-greedy makes the greatest progress per iteration throughout the tested noise range, while its relative computational performance improves as the noise level increases. At lower noise levels, Jacobi-G-max remains competitive in computation time, whereas gain-greedy becomes increasingly favorable as the tensors move farther from the exactly diagonalizable setting.

\begin{figure}[htbp]
\centering

\includegraphics[width=0.65\textwidth]{figs_final/legend_only.png}\\[0.4em]

\setlength{\tabcolsep}{4pt}
\renewcommand{\arraystretch}{1}

\begin{tabular}{@{}cc@{}}

\text{Fixed} & \text{Baseline} \\[0.2em]

\includegraphics[width=0.28\textwidth]
{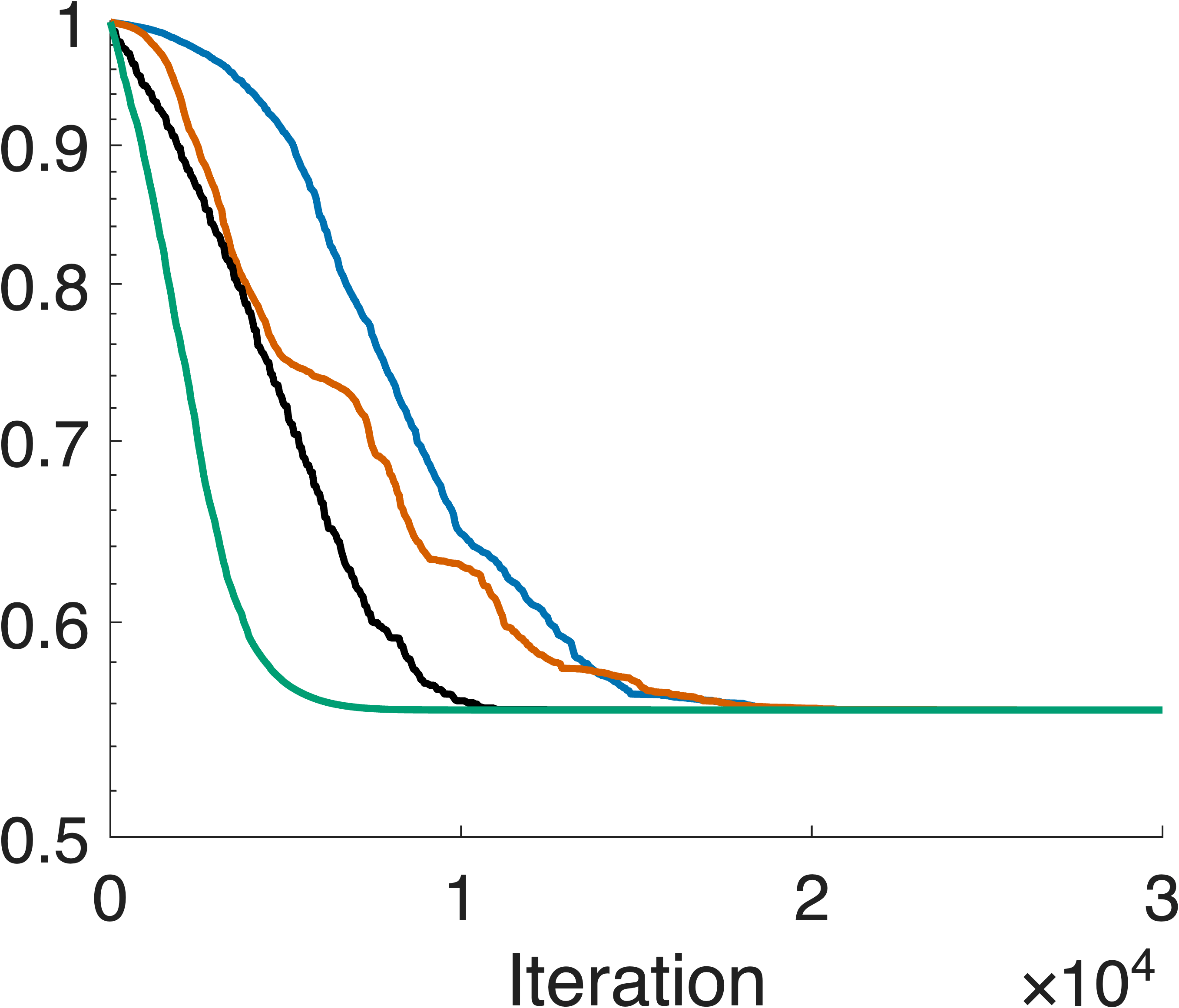}
&
\includegraphics[width=0.28\textwidth]
{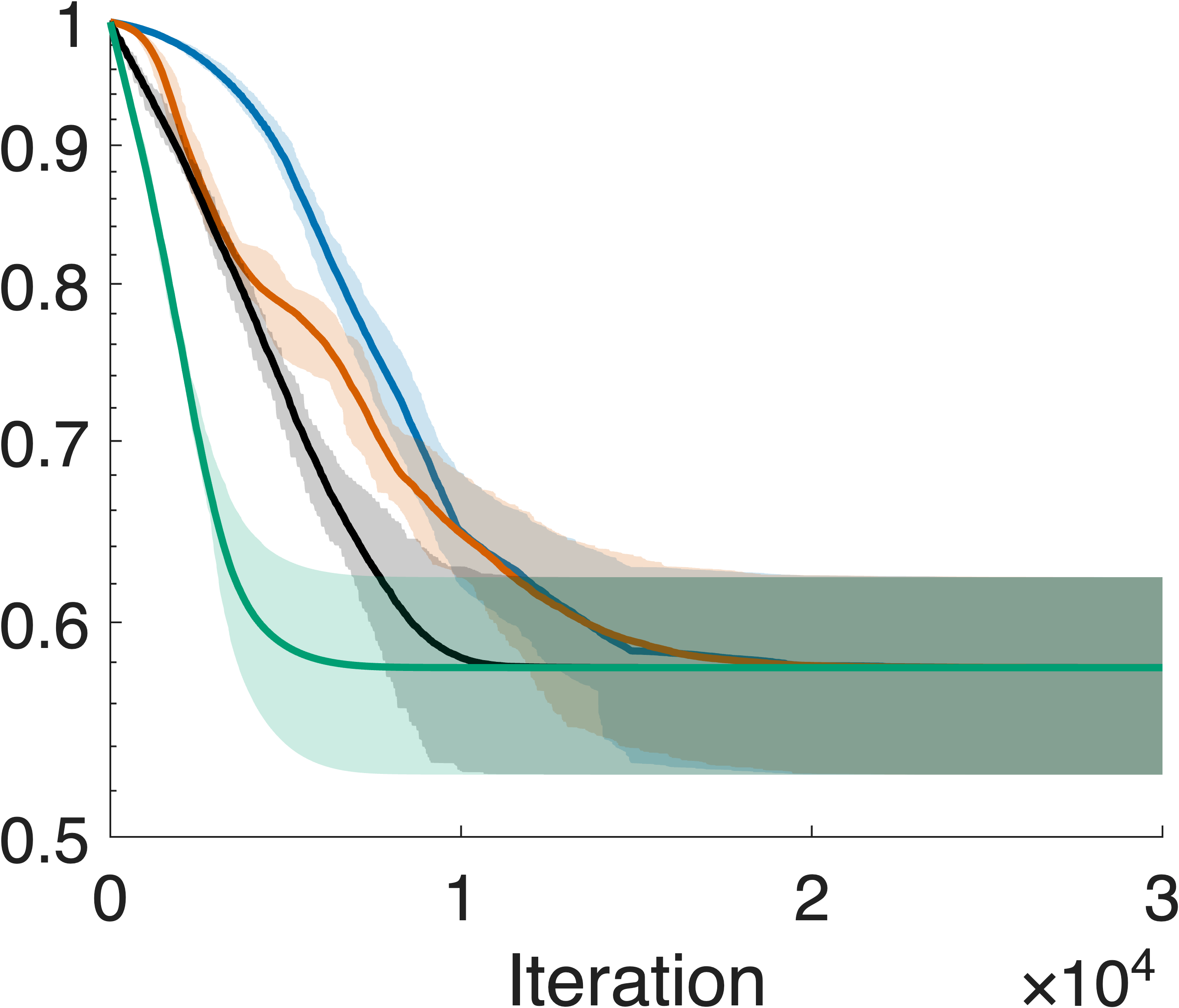}
\\[-0.1em]

\includegraphics[width=0.28\textwidth]
{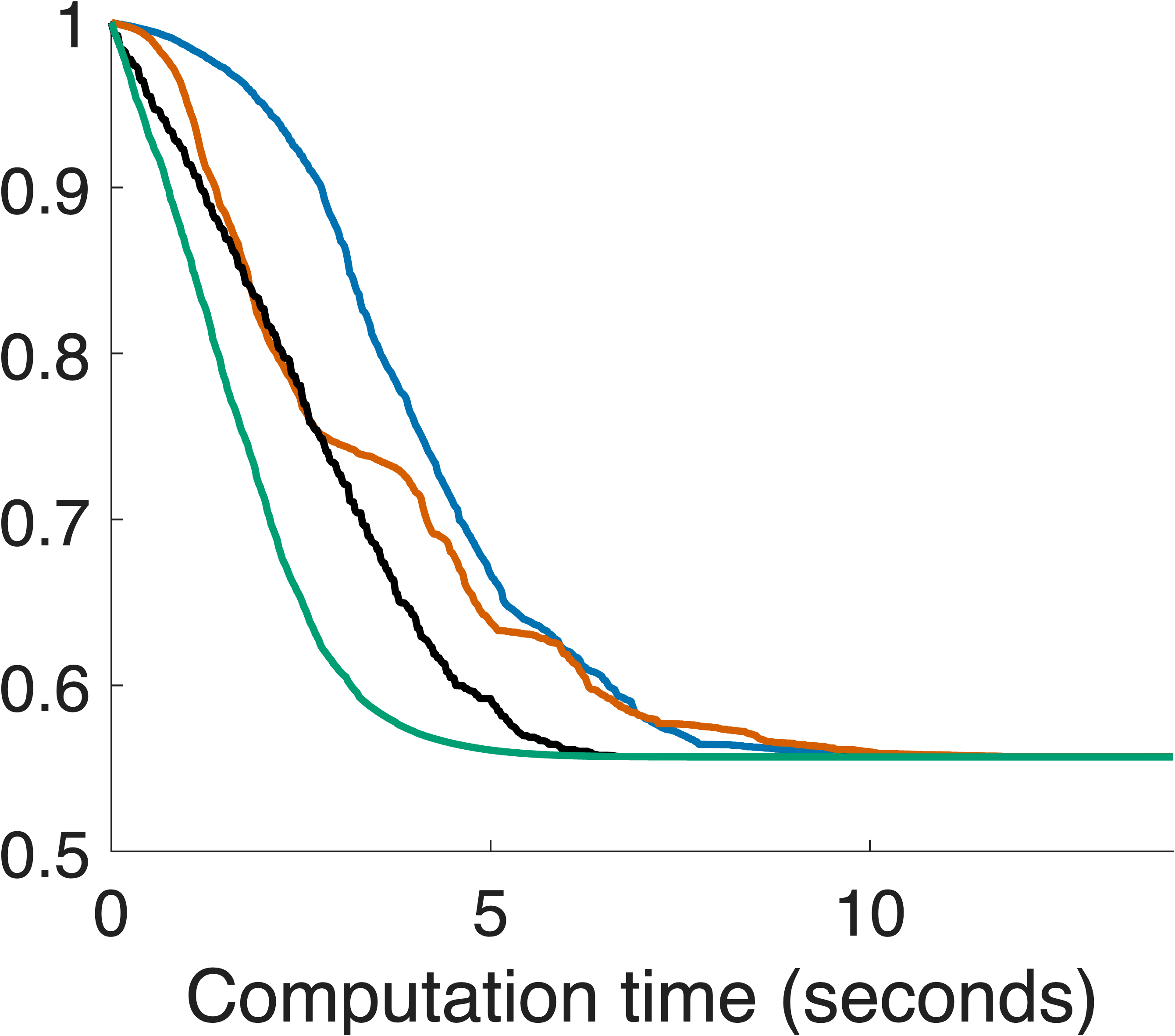}
&
\includegraphics[width=0.28\textwidth]
{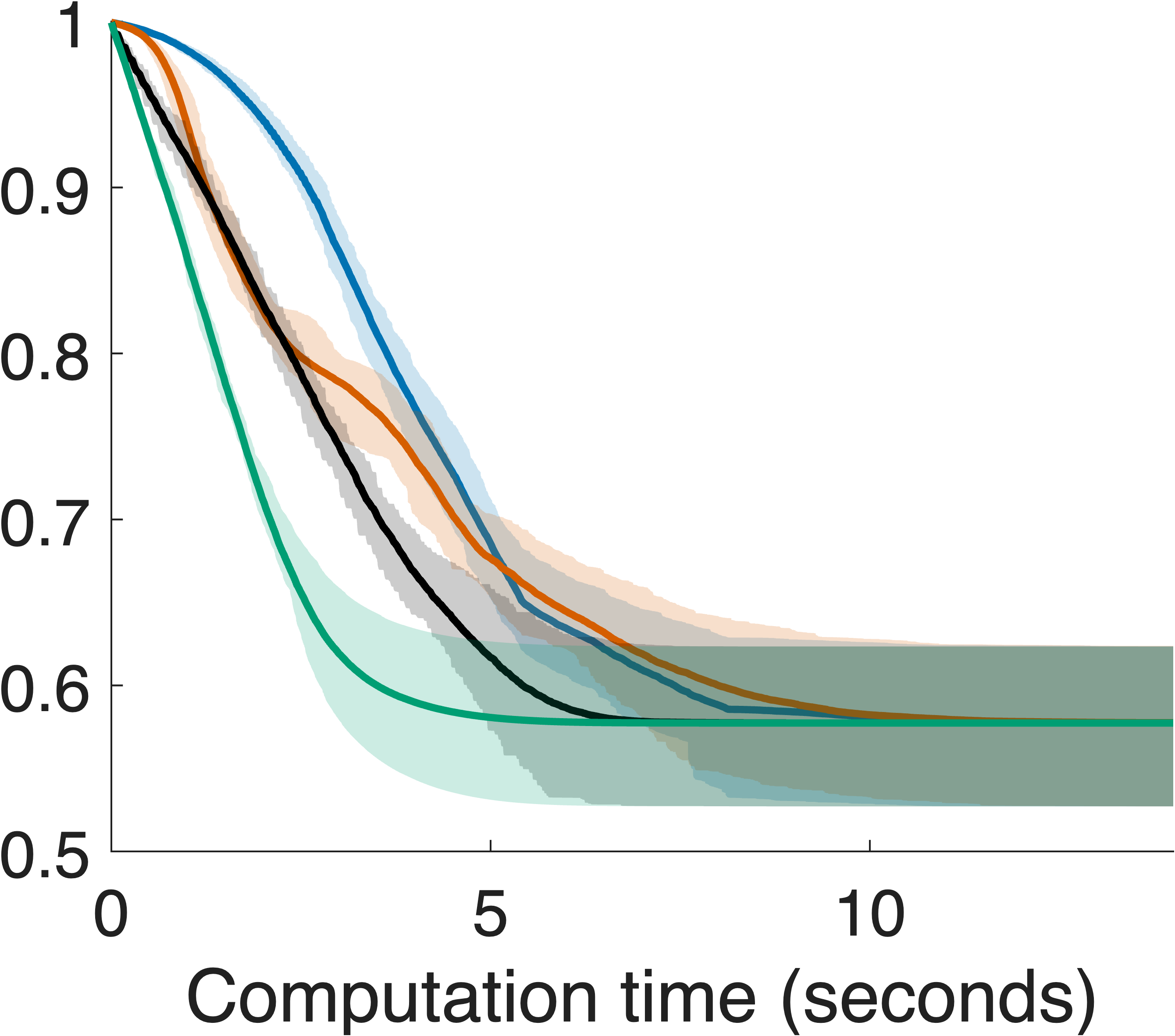}

\end{tabular}

\caption{Diagnostic comparison for $n=100$ and $\sigma=1$.
In the fixed setting, the diagonal tensor, orthogonal transformation,
and noise tensor are held fixed across trials. In the baseline setting,
all three are regenerated for each trial. The top row shows iteration
versus off-superdiagonal error, and the bottom row shows computation
time versus off-superdiagonal error.}
\label{fig:appendix_fixed_vs_baseline_n100}

\end{figure}

To better understand the variability observed across trials, Figure~\ref{fig:appendix_fixed_vs_baseline_n100} compares two additional experimental settings for \(n=100\) and \(\sigma=1\). In the fixed setting, the underlying diagonal tensor, orthogonal transformation, and noise realization are held fixed across trials. In the baseline setting, all three are regenerated independently for each trial. Repeated runs on the fixed problem produce essentially identical error trajectories, while the baseline experiments exhibit substantially greater variation. This comparison suggests that much of the spread observed across trials is associated with variation in the generated problem instances, rather than with repeated execution of the algorithms on the same tensor.

\end{document}